\documentclass[twoside,12pt,a4paper]{amsart}

\usepackage{latexsym}
\usepackage{amsmath}
\usepackage{amsfonts}
\usepackage{amsthm}
\usepackage{amssymb}
\usepackage{color}
\usepackage{tikz} 

\newcommand{\R}{\mathbb{R}}

\newtheorem{theorem}{Theorem}[section]
\newtheorem{remark}{Remark}[section]

\newtheorem{lemma}{Lemma}[section]

\numberwithin{equation}{section}

\usepackage[hidelinks,hyperfootnotes=false,bookmarksnumbered=true,
  pdftitle={Classical solutions of quasilinear hyperbolic systems with dissipative boundary feedback},
  pdfauthor={Cunming Liu}]{hyperref}
\allowdisplaybreaks[2]
\makeatletter
\renewenvironment{proof}[1][\proofname]{%
  \par\pushQED{\qed}\normalfont
  \topsep6\p@\@plus6\p@\relax
  \trivlist\item[\hskip\labelsep\bfseries #1\@addpunct{.}]\ignorespaces
}{\popQED\endtrivlist\@endpefalse}
\makeatother

\newcommand{\dd}{\,\mathrm d}
\newcommand{\I}{\mathrm{in}}
\newcommand{\Oout}{\mathrm{out}}
\newcommand{\thref}[1]{Theorem~\ref{#1}}
\newcommand{\lmref}[1]{Lemma~\ref{#1}}

\begin{document}

\makeatletter
\let\OriginalAMSSetTitle\@settitle
\renewcommand{\@settitle}{%
  \begingroup
  \let\uppercasenonmath\@gobble
  \OriginalAMSSetTitle
  \endgroup}
\makeatother
\title{Global Classical Solutions to Quasilinear Hyperbolic Systems with Large Initial Gradients and Dissipative Boundary Feedback}
\author{Cunming Liu$^{*}$}
\date{}

\maketitle
\markboth{C. Liu}
{Global classical solutions to quasilinear hyperbolic systems}

\vspace{-3mm}

\begin{center}
{\small School of Mathematical Sciences,
Qufu Normal University, 273165 Qufu, Shandong, China\\[2mm]}
\end{center}

\footnotetext{$*$\ The corresponding author. \ E-mail address:
liucunming1234@163.com (C. Liu)}

\vspace{5mm}

\begin{center}
\begin{minipage}{14cm}
  {\bf Abstract.} {\small
We study the global existence and stability of classical
solutions to strictly hyperbolic quasilinear systems on a
finite interval with nonlinear feedback at both endpoints.
Previous work established exponential stability for small
$C^1$ initial data under dissipative boundary conditions.
Under the condition $\rho(|K|)<1$, we establish exponential decay in $W^{1,1}$
throughout the classical lifespan for small $W^{1,1}$
initial data. Moreover, we prove global existence allowing
an arbitrarily large initial gradient in one linearly
degenerate characteristic field tangent to the boundary
manifold at its outflow endpoint, provided that the remaining
characteristic gradients are uniformly small. All the
remaining fields may be genuinely nonlinear.
Our key idea is a bilinear correction to the continuous
Glimm potential that, combined with weighted boundary
dissipation, controls repeated wave reflections and yields
interaction estimates independent of the initial gradient peak.
We apply our results to several physical models, including
nonisentropic Euler flow, thermal shallow water, and traffic flow.}
\end{minipage}
\end{center}

\vspace{7mm}


\vspace{4mm}
\noindent {\bf Mathematics Subject Classiﬁcation}  35L50; 35L60


\vspace{3mm}

\section{\large Introduction}\label{sec:intro}

We study the first-order quasilinear hyperbolic system
\begin{equation}\label{eq:sys}
  \frac{\partial u}{\partial t}
  +A(u)\frac{\partial u}{\partial x}=0
\end{equation}
on the strip $D=[0,\infty)\times[0,L]$, with nonlinear feedback at both
endpoints. Here $L>0$, $u=(u_1,\ldots,u_n)^T$ takes values in a neighborhood
$\Omega$ of the origin in $\mathbb{R}^n$, and $A$ is a smooth $n\times n$
matrix-valued function on $\Omega$.  We assume that \eqref{eq:sys} is strictly hyperbolic in $\Omega$, so that
$A(u)$ has $n$ distinct real eigenvalues
\begin{equation}\label{sup:eq:sys:a}
 \lambda_1(u)<\cdots<\lambda_n(u),\qquad u\in\Omega.
\end{equation}
Let $\mathcal N=\{1,\ldots,n\}$. For each $i\in\mathcal N$, let $l_i(u)$
and $r_i(u)$ be left and right eigenvectors associated with $\lambda_i(u)$,
respectively, so that
\begin{equation}\label{sup:eigenvectors}
  l_i(u)A(u)=\lambda_i(u)l_i(u),\qquad
  A(u)r_i(u)=\lambda_i(u)r_i(u).
\end{equation}
The right eigenvectors form a basis of $\mathbb{R}^n$.
Without loss of generality, we normalize the left and right
eigenvectors so that
\begin{equation}\label{sup:eq:sys:b}
l_i(u)r_j(u)=\delta_{ij},\qquad
r_i(u)^Tr_i(u)=1,\qquad i,j\in\mathcal{N},
\end{equation}
where $\delta_{ij}$  stands for Kronecker's symbol.
Throughout this paper, a classical solution means a $C^1$ solution whose  local existence and uniqueness to various initial-boundary value
problems for quasilinear hyperbolic systems have been
extensively studied (see, e.g., \cite{Li1994,LiYu1985}).

Generally speaking, the  $C^1$ solution of the 
systems \eqref{eq:sys} may develop singularities in finite time even for
arbitrarily small and smooth initial data (cf.~\cite{John1974}).  For example, in the inviscid Burgers equation
\begin{equation}\label{eq:burgers}
 u_t+uu_x=0,\qquad t>0,\quad x\in\R,
\end{equation}
the derivative $w=u_x$ along the characteristic curve $\mathcal C: x=\xi+tu_0(\xi)$ satisfies
\begin{equation}\label{sup:eq:burgers:a}
 \frac{\mathrm dw}{\mathrm dt}=-w^2,\qquad
 w(t,\xi+tu_0(\xi))=\frac{u_0'(\xi)}{1+tu_0'(\xi)}.
\end{equation}
Thus, if \(u_0'(\xi_0)=-M<0\), then \(u_x\) blows up by \(t=M^{-1}\), despite conservation of the \(L^\infty\) and \(L^1\) norms of \(u\) up to blow-up. We note that for general quasilinear hyperbolic systems \eqref{eq:sys}, the corresponding quadratic self-interaction term in the equation~\eqref{decow} for \(w_i=l_i(u)\partial_xu\) along the \(i\)th characteristic is given by
\begin{equation}\label{sup:eq:self}
-\bigl(\nabla\lambda_i(u)\cdot r_i(u)\bigr)w_i^2.
\end{equation}

The $i$-th characteristic field $\lambda_i(u)$ is called to be
\emph{genuinely nonlinear} in the sense of P.D. Lax \cite{Lax1957} if for any given $u\in \Omega$
\begin{equation}\label{sup:eq:gn}
  \nabla\lambda_i(u)\cdot r_i(u)\ne 0,
\end{equation}
and \emph{linearly degenerate} if
\begin{equation}\label{sup:eq:ld}
  \nabla\lambda_i(u)\cdot r_i(u)=0.
\end{equation}
System~\eqref{eq:sys} is said to be linearly degenerate if all
its characteristic fields are linearly degenerate.
For the Cauchy problem, Bressan~\cite{Bressan1988} established
the global existence of classical solutions to linearly
degenerate systems with compactly supported initial data of
small total variation. We refer to \cite{LiuLiu2014,LiuQu2013}
for related results on the stability of traveling waves. Li, Zhou, and Kong~\cite{LiZhouKong1994,LiZhouKong1997}
established global existence for sufficiently small $C^1$
initial data with compact support or suitable decay at infinity
under a weaker structural condition, known as weak linear
degeneracy.
More precisely, system~\eqref{eq:sys} is said to be weakly
linearly degenerate at the origin if
\begin{equation}\label{sup:eq:wld}
\lambda_i\bigl(u^{(i)}(s)\bigr)\equiv\lambda_i(0),
\qquad |s|\ll1,\quad \forall i\in\mathcal N,
\end{equation}
where \(u=u^{(i)}(s)\) denotes the $i$-th characteristic trajectory
passing through the origin, defined by
\begin{equation}
\begin{cases}
\dfrac{\mathrm{d}u^{(i)}(s)}{\mathrm{d}s}
=r_i\bigl(u^{(i)}(s)\bigr),\\[1.5ex]
u^{(i)}(0)=0.
\end{cases}
\label{eq:1.17}
\end{equation}  
Clearly, linear degeneracy implies weak linear degeneracy.
By constructing a continuous Glimm functional,
Zhou~\cite{ref22} further relaxed the smallness assumptions
on the initial data. Under \eqref{sup:eq:wld}, he established
global existence for $C^1$ initial data satisfying
\begin{equation}\label{sup:eq:curve:a}
 \int_{-\infty}^{+\infty}|u_0(x)|\,\mathrm dx
 \leqslant\frac{\varepsilon}{M},
 \qquad
 \int_{-\infty}^{+\infty}|u_0'(x)|\,\mathrm dx
 \leqslant\varepsilon,
\end{equation}
where
\begin{equation}\label{sup:eq:curve:b}
 M\stackrel{\mathrm{def}}{=}
 \sup_{x\in\mathbb R}|u_0'(x)|<+\infty,
\end{equation}
and $\varepsilon>0$ is sufficiently small and independent
of $M$. 
 Zhou and Yang~\cite{ZhouYang2010} extended this result to the mixed initial-boundary value problem for system~\eqref{eq:sys} on the half-line \(x\geq 0\). In constructing a continuous Glimm functional, they employed a moving characteristic boundary to eliminate the corresponding relative flux. On a finite interval, however, feedback at both endpoints may lead to repeated wave reflections. This raises a natural question: can global classical solutions with large initial gradients still be obtained in the presence of repeated boundary reflections and genuinely nonlinear characteristic fields?

Suppose that for some $1\le m<n$,
\begin{equation}\label{sup:eq:curve:c}
 \lambda_1(0)<\cdots<\lambda_m(0)<0<\lambda_{m+1}(0)<\cdots<\lambda_n(0).
\end{equation}
The signs persist near the equilibrium $u=0$. Write 
\begin{equation}\label{sup:eq:curve:d}
v_i=l_i(u)u,\quad 
 v_-=(v_1,\ldots,v_m)^T,\quad v_+=(v_{m+1},\ldots,v_n)^T.
\end{equation} 
  We consider system~\eqref{eq:sys} subject to the initial condition
\begin{equation}\label{INIT1.2}
t=0:\quad u=u_0(x),\qquad x\in[0,L],
\end{equation}
and the nonlinear feedback boundary conditions
\begin{equation}
\begin{cases}
x=0:\quad B^0(u)\stackrel{\mathrm{def}}{=}
v_+-H_+(v_-)=0,\\[2ex]
x=L:\quad B^L(u)\stackrel{\mathrm{def}}{=}
v_--H_-(v_+)=0,
\end{cases}
\label{eq:boundary}
\end{equation}
where $H_+$ and $H_-$ are smooth vector-valued functions
satisfying $H_\pm(0)=0$.
Throughout this paper, we assume that the initial data satisfy
the $C^1$ compatibility conditions at both corners $(0,0)$
and $(0,L)$. The linearized feedback matrix reads 
\begin{equation}\label{eq:K}
 K=\begin{pmatrix}0&DH_-(0)\\DH_+(0)&0\end{pmatrix}.
\end{equation}
We impose
\begin{equation}\tag{$A_1$}\label{A_1}
 \rho(|K|)<1,\qquad |K|=(|K_{ij}|)_{i,j=1}^n,
\end{equation}
where $\rho$ denotes the spectral radius. For comparison, let
$\mathcal D^+$ denote the positive diagonal matrices. For fixed
$r\in[1,\infty]$ consider the condition
\begin{equation}\tag{$S_r$}\label{S_r}
 \rho_r(K):=\inf_{\Delta\in\mathcal D^+}
 \|\Delta K\Delta^{-1}\|_{\ell^r\to\ell^r}<1 .
\end{equation}
It follows from \cite{CoronBastin2008,CoronNguyen2015,HayatLiZhou2026}
that, for every $r\in[1,\infty]$,
\begin{equation}\label{sup:eq:K:a}
 \rho_2(K)\leq\rho_r(K)\leq\rho_1(K)
 =\rho_\infty(K)=\rho(|K|).
\end{equation}
In particular, \eqref{S_r} with $r=2$ is the weakest among
these conditions and can be strictly weaker than \eqref{A_1}.

For classical solutions, Qin~\cite{Qin1985} and Li~\cite{Li1994}
established exponential stability in $C^1$ under dissipative
boundary conditions. Using a strict Lyapunov functional,
Coron et al.~\cite{CoronBastin2008} obtained exponential stability
in $H^2$. Li and Liu~\cite{LiLiu2015} studied the combined effects
of interior and boundary dissipation and proved global existence
and exponential decay for small initial data.
Under dissipative boundary conditions with small time‑periodic forcing, Qu ~\cite{Qu2020} proved
the existence of small periodic classical solutions and their stability.
These results require uniformly small initial gradients. 
For small $BV$ data, Coron et al.~\cite{CoronErvedoza2017}
established exponential decay in $BV$ for entropy solutions
of genuinely nonlinear $2\times2$ systems with positive
characteristic speeds. Coclite et al.~\cite{Coclite2026}
obtained similar results for the subsonic $p$-system on a
star-shaped network under sufficiently small feedback gains.
More recently, Bastin et al.~\cite{BastinCoronHayat2026}
proved global exponential stability in $L^1$ and $L^\infty$
for scalar conservation laws coupled only at the boundary,
allowing arbitrary bounded initial data. They identified the extension to systems with interior coupling
as an open research direction.
For systems with interior coupling and dissipative feedback at
both endpoints, a natural question arises: can global existence
and exponential decay of classical solutions still be established
when the initial gradient in one characteristic family is
arbitrarily large?
 
To address this question, in addition to \eqref{A_1}, we impose
two structural conditions on the $p$th characteristic family.
Without loss of generality, we assume that $1\leq p\leq m$,
so that this family is outgoing at $x=0$.
We require that the $p$th characteristic field be linearly
degenerate near the equilibrium,
\begin{equation}
 \nabla_u\lambda_p(u)r_p(u)=0,
 \qquad |u|\ll 1.
 \tag{$A_2$}\label{A_2}
\end{equation}
and   tangent to the boundary manifold $\{u:B^0(u)=0\}$,
\begin{equation}
 \nabla B^0(u)r_p(u)=0,
 \qquad B^0(u)=0,\quad |u|\ll 1.
 \tag{$A_3$}\label{A_3}
\end{equation}
Condition~\eqref{A_2} eliminates quadratic self-interactions
within the $p$th family, while condition~\eqref{A_3} prevents
outgoing waves of this family from generating reflected
waves at $x=0$.

Our main results can be summarized as follows.
Under condition~\eqref{A_1} alone, we establish exponential
decay in $W^{1,1}$ and a quadratic wave interaction estimate
for sufficiently small $W^{1,1}$ initial data throughout the
lifespan of the classical solution.
Under the additional conditions~\eqref{A_2} and~\eqref{A_3},
we establish global existence, provided that the initial
gradients in all characteristic families except the $p$th
are sufficiently small in $L^\infty$.
The smallness threshold is independent of the initial
gradient peak in the $p$th family, which may be arbitrarily
large even when all the remaining characteristic fields
are genuinely nonlinear.

The main difficulty arises from repeated wave reflections at
both fixed boundaries. For two oppositely propagating waves,
the time derivative of the continuous Glimm interaction potential
contains two nonnegative boundary terms, one at each endpoint.
These terms involve individual characteristic families, whereas
condition~\eqref{A_1} provides only collective boundary dissipation.
To overcome this difficulty, we introduce exponential weights
that decrease along the characteristic directions and derive
weighted $L^1$ estimates for the waves and their boundary traces.
Our key observation is that both boundary terms can be controlled
by the time derivative of the product of two quantities, each
accounting for the initial wave strength, source terms, time
weight, and incoming flux of the corresponding wave.
This approach preserves the bilinear structure of the interaction
estimate, with constants independent of both the lifespan and
the gradient magnitudes of the solution.

\section{\large Main results}\label{sec:main}
Throughout this paper, we write $L^q=L^q(J)$ for
$1\leq q\leq\infty$ and $W^{1,1}=W^{1,1}(J)$.
We denote the Euclidean norm of a state vector $u$ by $|u|$
and define the $L^1$-norm of the wave vector $w$ by
\begin{equation}\label{sup:start2:a}
 \|w(t)\|_1=\sum_{i=1}^n\int_J|w_i(t,x)|\,\mathrm dx.
\end{equation}
Choose $r_0>0$ sufficiently small such that
\begin{equation}\label{eq:ball}
 \overline B_{r_0}(0):=\{u\in\R^n:|u|\leq r_0\}\subset\Omega.
\end{equation}
By strict hyperbolicity~\eqref{sup:eq:sys:a} and the noncharacteristic boundary
assumption~\eqref{sup:eq:curve:c}, reducing $r_0$ if necessary, there exist positive
constants $\lambda_*$, $\lambda^*$ and $\sigma_0$ such that,
for all $u\in\overline B_{r_0}(0)$,
\begin{equation}\label{eq:speed}
 \begin{aligned}
  0<\lambda_*\leq|\lambda_j(u)|\leq\lambda^*,\quad 
  \lambda_k(u)-\lambda_j(u)\geq\sigma_0>0,\quad
  j,k\in\mathcal N,\quad j<k.
 \end{aligned}
\end{equation}
Throughout the paper, $C$ denotes a generic positive constant
that may vary from line to line and depends only on the system,
the boundary maps, the chosen neighborhood and $L$,
but is independent of time and the   solution
under consideration.

\begin{theorem}\label{th:low}
Assume that \eqref{A_1} holds. There exist constants
$\varepsilon_0,C,\nu>0$ such that, for any initial data
$u_0\in C^1(J;\R^n)$ satisfying the $C^1$ compatibility
conditions and the smallness condition
\begin{equation}\label{sup:eq:speed:a}
 \varepsilon:=\|u_0\|_{W^{1,1}}=\|u_0\|_{L^1}+\|u_0'\|_{L^1}
 \le\varepsilon_0,
\end{equation}
the corresponding classical solution $u$ of
\eqref{eq:sys}, \eqref{INIT1.2} and \eqref{eq:boundary}
satisfies the following estimates on every strip
$D_T=[0,T]\times J$ within its lifespan:
\begin{equation}\label{eq:low}
 \|u(t)\|_{W^{1,1}}+\|u(t)\|_{L^\infty}\le C\varepsilon e^{-\nu t},
 \qquad 0\le t\le T .
\end{equation}
Moreover, setting $w_i=l_i(u)u_x$ and $W_0=\|w(0)\|_1$,
we have
\begin{equation}\label{eq:quad}
 \sum_{j<k}\int_0^T\!\!\int_J
 e^{\nu t}|w_jw_k|\,\mathrm dx\,\mathrm dt
 \leq CW_0^2.
\end{equation}
The constants $\varepsilon_0$, $C$ and $\nu$ are independent
of both $T$ and $\|u_0'\|_{L^\infty}$.
\end{theorem}

Let $\mathcal Q=\{1,\ldots,m\}$ and
$\mathcal R=\{m+1,\ldots,n\}$.
Fix $p\in\mathcal Q$ and let
$\mathcal G=\mathcal N\setminus\{p\}$ denote the index set
of the remaining characteristic families. Define
\begin{equation}\label{sup:eq:quad:a}
 g_0:=\max_{i\in\mathcal G}
 \|l_i(u_0)u_0'\|_{L^\infty},
 \qquad
 M:=\|l_p(u_0)u_0'\|_{L^\infty}.
\end{equation}

 \begin{theorem}\label{th:global}
Assume that \eqref{A_1}, \eqref{A_2} and \eqref{A_3} hold.
There exist constants $\varepsilon_1,C,\nu>0$ such that,
for any initial data $u_0\in C^1(J;\R^n)$ satisfying
the $C^1$ compatibility conditions and the smallness condition
\begin{equation}\label{eq:small}
 \|u_0\|_{W^{1,1}}+g_0\leq\varepsilon_1,
\end{equation}
the mixed initial-boundary value problem
\eqref{eq:sys}, \eqref{INIT1.2} and \eqref{eq:boundary}
admits a unique global classical solution
$u\in C^1([0,\infty)\times J;\R^n)$.

The estimates in \thref{th:low} hold for every $T>0$.
Moreover, after reducing $\nu$ if necessary, we have
for all $t\geq0$,
\begin{align}
 \max_{i\in\mathcal G}\|w_i(t)\|_{L^\infty}
 &\leq Cg_0 e^{-\nu t},\label{eq:gg}\\
 \|w_p(t)\|_{L^\infty}
 &\leq C(M+g_0)e^{-\nu t}.\label{eq:pp}
\end{align}
In particular, the initial gradient $M$ in the $p$th
characteristic family may be arbitrarily large, and the
constants $\varepsilon_1$, $C$ and $\nu$ are independent of $M$.
\end{theorem}

\begin{remark}\label{rem:large}
 In Theorem \ref{th:global},  all fields in $\mathcal G$ may be genuinely nonlinear. The identities
$u_x=\sum_i w_i r_i(u)$ and $u_t=-\sum_i\lambda_i(u)w_i r_i(u)$
follow from duality and \eqref{eq:sys}. Thus \eqref{eq:gg} and
\eqref{eq:pp} yield
\begin{equation}\label{sup:eq:pp:a}
 \|u_x(t)\|_{L^\infty}+\|u_t(t)\|_{L^\infty}
 \le C(M+g_0)e^{-\nu t},\qquad t\ge0.
\end{equation}\end{remark}

\begin{remark}\label{rem:laererge}
 In Section~\ref{sec:counterexamples}, we present three counterexamples illustrating
the role of the assumptions in \thref{th:global}.
The first two show that omitting either \eqref{A_2} or
\eqref{A_3} may lead to finite-time gradient blow-up,
even when all the other hypotheses are satisfied.
The third shows that, even under \eqref{A_2} and \eqref{A_3},
replacing \eqref{A_1} by the weaker condition
{\hyperref[S_r]{$(S_2)$}} can lead to Lyapunov instability of the
zero equilibrium in $W^{1,1}$, in which case \eqref{eq:low} fails.
\end{remark}


\section{\large Wave decomposition and boundary dissipation}
\label{sec:waves}

For compatible initial data $u_0\in C^1(J;\R^n)$ with
$\|u_0\|_{L^\infty}$ sufficiently small, the local existence
and uniqueness theory \cite{Li1994,LiYu1985} ensures that
the mixed initial-boundary value problem
\eqref{eq:sys}, \eqref{INIT1.2} and \eqref{eq:boundary} admits
a unique classical solution $u$ on its maximal existence
interval $[0,T_{\max})$, where $0<T_{\max}\leq+\infty$.
Fix $0<T<T_{\max}$ and set $D_T=[0,T]\times J$.
Throughout this section, we assume that
$u(t,x)\in\overline B_{r_0}(0)$ for all $(t,x)\in D_T$.
This assumption will be justified by the a priori estimates
in Section~\ref{sec:proofs} under the hypotheses
of \thref{th:low}.

\subsection{Wave decomposition formulas}\label{sec:decomp}
From $v_i=l_i(u)u$ and $w_i=l_i(u)u_x$, we have 
\begin{equation}\label{sup:start3:a}
 u=\sum_k v_k r_k(u),\qquad u_x=\sum_k w_k r_k(u).
\end{equation}
Let
\begin{equation}\label{sup:direction}
\frac{\mathrm d}{\mathrm d_i t}
=\frac{\partial}{\partial t}
+\lambda_i(u)\frac{\partial}{\partial x}
\end{equation}
denote the derivative along the $i$th characteristic.
The classical wave decomposition formulas give
(see \cite{Li1994,ref22})
\begin{equation}\label{sup:start3:b}
 \frac{\mathrm d v_i}{\mathrm d_i t}=\sum_{j,k}\beta_{ijk}v_jw_k,\qquad
 \beta_{ijk}=(\lambda_k-\lambda_i)l_i\nabla r_jr_k,\qquad
 \beta_{iji}=0 .
\end{equation}
In conservative form these read
\begin{equation}\label{sup:start3:c}
 \partial_t v_i+\partial_x(\lambda_i v_i)=\sum_{j,k}B_{ijk}v_jw_k,
 \qquad B_{ijk}=\beta_{ijk}+\delta_{ij}\nabla\lambda_i r_k .
\end{equation}
Similarly, the   variables $w_i$ satisfy  
\begin{equation}\label{decow}
\frac{\mathrm d w_i}{\mathrm d_i t}
=\sum_{j,k=1}^n\gamma_{ijk}(u)w_jw_k,
\end{equation}
where
\begin{equation}\label{sup:eq:gamma}
\begin{aligned}
\gamma_{ijk}(u)
={}&\frac12\bigl(\lambda_j(u)-\lambda_k(u)\bigr)
l_i(u)
\bigl(\nabla r_k(u)r_j(u)-\nabla r_j(u)r_k(u)\bigr)\\
&-\frac12\bigl(
\nabla\lambda_i(u)r_j(u)\delta_{ik}
+\nabla \lambda_i(u)r_k(u)\delta_{ij}
\bigr).
\end{aligned}
\end{equation}
It is obvious that 
\begin{equation}\label{sup:eq:gamma:other}
\gamma_{ijj}(u)\equiv0,\qquad j\neq i,
\end{equation}
and
\begin{equation}\label{sup:eq:gamma:self}
\gamma_{iii}(u)=-\nabla\lambda_i(u)r_i(u).
\end{equation}
In particular, if the $p$th characteristic field is
linearly degenerate, then
\begin{equation}\label{sup:eq:gamma:p}
\gamma_{pjj}(u)\equiv0,
\qquad \forall j\in\mathcal N.
\end{equation}
Writing the evolution equations~\eqref{decow} for $w_i$ in conservative
form, we obtain
\begin{equation}\label{eq:wave-conservative}
\partial_t w_i+\partial_x(\lambda_i(u)w_i)=G_i,\quad G_i=\sum_{j,k=1}^n\Gamma_{ijk}(u)w_jw_k,
\end{equation}
with 
\begin{equation}\label{sup:eq:Gamma}
\begin{aligned}
\Gamma_{ijk}(u)
={}&\frac12\bigl(\lambda_j(u)-\lambda_k(u)\bigr)l_i(u)  
\bigl(\nabla r_k(u)r_j(u)-\nabla r_j(u)r_k(u)\bigr).
\end{aligned}
\end{equation}
Clearly,
\begin{equation}\label{eq:Gamma-cancellation}
\Gamma_{ijj}(u)\equiv0,
\qquad \forall i,j\in\mathcal N
\end{equation}
and 
\begin{equation}\label{eq:Gbound}
 \sum_i|G_i|\le C_G\sum_{j<k}|w_jw_k| .
\end{equation}
Let  $q_i=\lambda_iw_i=-l_i(u)u_t$. From \eqref{eq:wave-conservative},  we find
\begin{equation}\label{eq:qflow}
 \begin{aligned}
 \frac{\mathrm d q_i}{\mathrm d_i t}=\lambda_iG_i-w_i\sum_k(\nabla_u\lambda_i r_k)q_k=:F_i(u,q).
 \end{aligned}
\end{equation}
So $F$ is quadratic in $q$ with smooth
coefficients in $u$.  

\subsection{Boundary dissipation}\label{sec:boundary}
Write $q_-=(q_1,\ldots,q_m)^T$, $q_+=(q_{m+1},\ldots,q_n)^T$ and
$R_-=(r_1,\ldots,r_m)$, $R_+=(r_{m+1},\ldots,r_n)$. Then
\begin{equation}\label{eq:ut}
 u_t=-R_-(u)q_--R_+(u)q_+ .
\end{equation}
At $x=0$, differentiation of \eqref{eq:boundary} in time yields
\begin{equation}\label{eq:diffbc}
 \nabla_u B^0(u)R_-(u)q_-+\nabla_u B^0(u)R_+(u)q_+=0 .
\end{equation}
Since $\nabla v_i(0)=l_i(0)$, we have
\begin{equation}\label{sup:eq:diffbc:a}
 \nabla B^0(0)R_+(0)=I_{n-m},\qquad
 \nabla B^0(0)R_-(0)=-DH_+(0).
\end{equation}
The first block remains uniformly invertible near $0$. Solving
\eqref{eq:diffbc} for the incoming flux gives
\begin{equation}\label{eq:left}
 q_+(t,0)=K_+(u(t,0))q_-(t,0),
\end{equation}
where
\begin{equation}\label{eq:Kplus}
 K_+(u)=-\bigl(\nabla B^0(u)R_+(u)\bigr)^{-1}\nabla B^0(u)R_-(u).
\end{equation}
At $x=L$, $\nabla B^L(0)R_-(0)=I_m$ and
$\nabla B^L(0)R_+(0)=-\nabla H_-(0)$. The same calculation gives
\begin{equation}\label{eq:right}
 q_-(t,L)=K_-(u(t,L))q_+(t,L),
\end{equation}
with
\begin{equation}\label{eq:Kminus}
 K_-(u)=-\bigl(\nabla B^L(u)R_-(u)\bigr)^{-1}\nabla B^L(u)R_+(u).
\end{equation}
In particular, it holds that $K_\pm(0)=\nabla H_\pm(0)$.

For weights $a_i\ge1$, define the total incoming and outgoing fluxes by
\begin{equation}\label{sup:eq:Kminus:a}
 \begin{aligned}
 \mathcal D_w^\I(t)&=\sum_{i\in\mathcal R}a_i|q_i(t,0)|
                  +\sum_{i\in\mathcal Q}a_i|q_i(t,L)|,\\
 \mathcal D_w^\Oout(t)&=\sum_{i\in\mathcal Q}a_i|q_i(t,0)|
                  +\sum_{i\in\mathcal R}a_i|q_i(t,L)|.
 \end{aligned}
\end{equation}
\begin{lemma}[Weighted boundary dissipation]\label{lem:boundary}
Assume that \eqref{A_1} holds. Then there exist positive
weights $a_i\geq1$, $i\in\mathcal N$, and a constant
$\theta\in(0,1)$ such that, for sufficiently small $r_0>0$,
every classical solution $u$ satisfying
$\|u\|_{L^\infty(D_T)}\leq r_0$ obeys
\begin{equation}\label{eq:both}
 \begin{aligned}
 \sum_{i\in\mathcal R}a_i|q_i(t,0)|
 &\leq\theta\sum_{i\in\mathcal Q}a_i|q_i(t,0)|,\\
 \sum_{i\in\mathcal Q}a_i|q_i(t,L)|
 &\leq\theta\sum_{i\in\mathcal R}a_i|q_i(t,L)|
 \end{aligned}
\end{equation}
for all $t\in[0,T]$.
In particular,
\begin{equation}\label{eq:total}
 \mathcal D_w^\I(t)\leq\theta\mathcal D_w^\Oout(t),
 \qquad 0\leq t\leq T,
\end{equation}
where  $a_i$, $\theta$ are independent
of both $T$ and the particular solution under consideration.
\end{lemma}
\begin{proof}
Equations \eqref{eq:left} and \eqref{eq:right} can be written as
\begin{equation}\label{eq:matrix}
 q_\I(t)=\mathcal K(t)q_\Oout(t),
\end{equation}
where $q_\I(t)=(q_-(t,L)^T,q_+(t,0)^T)^T$,
$q_\Oout(t)=(q_-(t,0)^T,q_+(t,L)^T)^T$ and
\begin{equation}\label{eq:matrixblocks}
 \mathcal K(t)=\begin{pmatrix}
  0&K_-(u(t,L))\\ K_+(u(t,0))&0
 \end{pmatrix}.
\end{equation}
The two blocks are evaluated at different states. From the continuity of $\mathcal K$,  we have $\|\mathcal K(t)-K\|\le Cr_0$ when   
$|u(t,0)|,|u(t,L)|\le r_0$.  
By \eqref{A_1}, the   series
\begin{equation}\label{sup:eq:matrixblocks:a}
 a=(I-|K|^T)^{-1}\mathbf1
   =\sum_{k=0}^\infty(|K|^T)^k\mathbf1
   \ge\mathbf1
\end{equation}
converges, where $\mathbf 1=(1,\ldots,1)^T$. The above inequality follows componentwise from the zeroth term
and the nonnegativity of every other term. Therefore
\begin{equation}\label{sup:eq:matrixblocks:b}
 |K|^Ta=a-\mathbf1\le\theta_0a,\qquad
 \theta_0=\max_i(1-1/a_i)<1 .
\end{equation}
Fix $\theta_0<\theta<1$. It follows from the   continuity of $\mathcal K$ that 
\begin{equation}\label{eq:leftweight}
 |\mathcal K(t)|^Ta\le\theta a,\qquad 0\le t\le T .
\end{equation}
Writing $a=(a_-^T,a_+^T)^T$ and using the block structure~\eqref{eq:matrixblocks}, we obtain
$|K_+|^Ta_+\le\theta a_-$ and $|K_-|^Ta_-\le\theta a_+$ at the
respective endpoints. Thus
\begin{equation}\label{sup:eq:leftweight:a}
 \begin{aligned}
 a_+^T|q_+(t,0)|&\le a_+^T|K_+|\,|q_-(t,0)|
                 \le\theta a_-^T|q_-(t,0)|,\\
 a_-^T|q_-(t,L)|&\le a_-^T|K_-|\,|q_+(t,L)|
                 \le\theta a_+^T|q_+(t,L)|.
 \end{aligned}
\end{equation}
This proves \eqref{eq:both}. Adding the inequalities gives \eqref{eq:total}.
\end{proof}

\subsection{A Poincar\'e-type inequality}
\begin{lemma}\label{lem:poincare}
Assume that  \eqref{A_1} holds. For $r_0$ sufficiently small, every $u\in C^1(J;\R^n)$
with $B^0(u(0))=B^L(u(L))=0$ and $\|u\|_\infty\le r_0$ satisfies
\begin{equation}\label{eq:Poincare}
 \|u\|_{L^\infty}+\|u\|_{L^1}\le C\|u_x\|_{L^1}.
\end{equation}
\end{lemma}
\begin{proof}
Let $\mathcal B(u)=(B^L(u)^T,B^0(u)^T)^T$ and let $\mathcal L(u)$
have rows $l_i(u)$. The order of the two blocks gives
\begin{equation}\label{sup:eq:Poincare:a}
 \nabla_u\mathcal B(0)=(I-K)\mathcal L(0).
\end{equation}
This matrix is invertible since $\rho(K)\le\rho(|K|)<1$ and
$\mathcal L(0)$ is invertible. By the inverse function theorem and
$\mathcal B(0)=0$, for a sufficiently small $r_0$,
\begin{equation}\label{eq:statepoint}
 |u|\le C\bigl(|B^0(u)|+|B^L(u)|\bigr),\qquad |u|\le r_0.
\end{equation}
For $x\in J$, the two boundary conditions imply
\begin{equation}\label{sup:eq:statepoint:a}
 |B^0(u(x))|\le C\int_0^x|u_x(y)|\dd y,\qquad
 |B^L(u(x))|\le C\int_x^L|u_x(y)|\dd y.
\end{equation}
Substitution into \eqref{eq:statepoint} gives the supremum bound.
Integrating over $J$ gives the $L^1$ bound.
\end{proof}

\section{\large Two weighted estimates for balance laws}\label{sec:lemmas}

For related interaction estimates on the line and the half‑line, see [29, Lemma 3.2] and
[30, Lemma 3.2], respectively. Here we retain the incoming fluxes at both endpoints.
The first lemma controls the total wave strength and the boundary values of the waves. The second estimates the interaction between two waves. In Section~\ref{sec:proofs}, we combine these two lemmas  to  close the \(W^{1,1}\) estimate.
\subsection{The weighted integral estimate}
Consider the balance laws
\begin{equation}\label{eq:bal}
  \partial_t z_i+\partial_x(c_i z_i)=f_i
  \qquad\text{in }(0,T)\times(0,L),\quad i\in\mathcal N,
\end{equation}
where $f_i\in C(D_T)$ and $c_i\in C^1(D_T)$.
With the index sets of Section~\ref{sec:main}, assume throughout $D_T$ that
\begin{equation}\label{sup:eq:bal:a}
  0<\lambda_*\le |c_i|\le\lambda^*,\qquad
  c_i<0\ \ (i\in\mathcal Q),\qquad c_i>0\ \ (i\in\mathcal R).
\end{equation}
Write $q_i=c_i z_i$. 
For fixed weights $a_i\ge1$, define the incoming and outgoing fluxes by
\begin{equation}\label{sup:eq:bal:c}
\begin{aligned}
  \mathcal D_z^{\mathrm{in}}(t)
  &=\sum_{i\in\mathcal Q}a_i|q_i(t,L)|
    +\sum_{i\in\mathcal R}a_i|q_i(t,0)|,\\
  \mathcal D_z^{\mathrm{out}}(t)
  &=\sum_{i\in\mathcal Q}a_i|q_i(t,0)|
    +\sum_{i\in\mathcal R}a_i|q_i(t,L)|.
\end{aligned}
\end{equation}
Set
\begin{equation}\label{sup:eq:bal:d}
 \operatorname{Tr}z(t)=\sum_i\bigl(|z_i(t,0)|+|z_i(t,L)|\bigr),\qquad
 \mathcal A_\nu(z;T)=\|z(0)\|_1+
 \int_0^T e^{\nu t}\|f(t)\|_1\,\mathrm dt .
\end{equation}

To obtain interior dissipation while retaining strict boundary
dissipation, we choose a weight that decreases in the direction of
propagation of each family. For $\eta>0$, let
\begin{equation}\label{defip}
 P_i(x)=
 \begin{cases}
 a_i e^{\eta x},&i\in\mathcal Q,\\
 a_i e^{\eta(L-x)},&i\in\mathcal R,
 \end{cases}
\end{equation}
and define the weighted wave strength by
\begin{equation}\label{sw:weight}
 E_z(t)=\sum_i\int_J P_i(x)|z_i(t,x)|\,\mathrm dx .
\end{equation}

\begin{lemma}[Weighted $L^1$ estimate]\label{lem:mass}
Let $z$ satisfy \eqref{eq:bal}. Assume that for some $\theta\in(0,1)$,
\begin{equation}\label{L1boundarydiss}
  \mathcal D_z^{\mathrm{in}}(t)
  \le\theta\mathcal D_z^{\mathrm{out}}(t)
  \qquad (0\le t\le T).
\end{equation}
Fix $0<\eta<L^{-1}\log(1/\theta)$ and set
$\omega=\eta\lambda_*$, $\delta=1-\theta e^{\eta L}$ and
$P^*=e^{\eta L}\max_i a_i$. Then 
\begin{equation}\label{sw:diss}
 E_z'(t)+\omega E_z(t)+\delta\mathcal D_z^{\mathrm{out}}(t)
 \le P^*\|f(t)\|_1,\quad t\in(0,T).
\end{equation}
Moreover, for every $0\le\nu\le\nu_*:=\omega/2$,
\begin{equation}\label{sw:final}
 \sup_{0\le t\le T}e^{\nu t}\|z(t)\|_1
 +\int_0^T e^{\nu t}
 \bigl(\|z(t)\|_1+\operatorname{Tr}z(t)\bigr)\,\mathrm dt
 \le C\mathcal A_\nu(z;T).
\end{equation}
The constants $C$ and $\nu_*$ are independent of $T$ and
$\max_i\|\partial_x c_i\|_{L^\infty(D_T)}$.
\end{lemma}

\begin{proof}
  With
$\operatorname{sgn}(0)=0$, the chain rule gives
\begin{equation}\label{sup:sw:final:a}
 \partial_t|z_i|+\partial_x(c_i|z_i|)
 =\operatorname{sgn}(z_i)
   \bigl(\partial_t z_i+\partial_x(c_i z_i)\bigr)
 =\operatorname{sgn}(z_i)f_i.
\end{equation}
Integration by parts against $P_i$ in \eqref{defip} gives, for a.e. $t$,
\begin{equation}\label{sw:trace}
 \begin{aligned}
 \frac{\mathrm d}{\mathrm dt}\int_J P_i|z_i|\,\mathrm dx
 &=P_i(0)c_i(t,0)|z_i(t,0)|-P_i(L)c_i(t,L)|z_i(t,L)|\\
 &\quad+\int_J\bigl(c_iP_i'|z_i|
         +P_i\operatorname{sgn}(z_i)f_i\bigr)\,\mathrm dx .
 \end{aligned}
\end{equation}
Since $P_i$ equals $a_i e^{\eta L}$ at inflow and $a_i$ at outflow, the boundary terms sum to
\begin{equation}\label{sup:sw:trace:a}
 e^{\eta L}\mathcal D_z^{\mathrm{in}}(t)
   -\mathcal D_z^{\mathrm{out}}(t)
 \le -\delta\mathcal D_z^{\mathrm{out}}(t)
\end{equation}
by \eqref{L1boundarydiss}. Since \begin{equation}\label{sup:sw:trace:b}
c_iP_i'=-\eta|c_i|P_i\le-\omega P_i,\quad1\le P_i\le P^*,
\end{equation} summing \eqref{sw:trace} over $i$ gives
\eqref{sw:diss}.

Multiply \eqref{sw:diss} by $e^{\nu t}$ and integrate from $0$ to
$\tau\in[0,T]$. Using $\omega-\nu\ge\omega/2$ and
$E_z(0)\le P^*\|z(0)\|_1$, we find
\begin{equation}\label{SUmes}
 e^{\nu\tau}E_z(\tau)
 +\int_0^\tau e^{\nu t}\Bigl(\frac{\omega}{2}E_z(t)
 +\delta\mathcal D_z^{\mathrm{out}}(t)\Bigr)\,\mathrm dt
 \le P^*\mathcal A_\nu(z;T).
\end{equation}
The outgoing flux controls both traces since
\begin{equation}\label{sup:SUmes:a}
 \lambda_*\operatorname{Tr}z(t)
 \le\mathcal D_z^{\mathrm{in}}(t)+\mathcal D_z^{\mathrm{out}}(t)
 \le(1+\theta)\mathcal D_z^{\mathrm{out}}(t).
\end{equation}
Since $\|z(t)\|_1\le E_z(t)$, bounding the first term of \eqref{SUmes}
uniformly in $\tau$ and the integral at $\tau=T$ gives \eqref{sw:final} with
\begin{equation}\label{sup:SUmes:b}
 C=P^*\left(1+\frac{2}{\omega}
             +\frac{1+\theta}{\lambda_*\delta}\right).
\end{equation}
\end{proof}

\subsection{Interaction of waves with distinct speeds}
Consider the scalar balance laws
\begin{equation}\label{wp:system}
 \begin{cases}
  \partial_t\phi+\partial_x(\lambda\phi)=F,\\[2pt]
  \partial_t\psi+\partial_x(\mu\psi)=G,
 \end{cases}
 \qquad (t,x)\in(0,T)\times(0,L),
\end{equation}
where $\lambda,\mu\in C^1(D_T)$ and $F,G\in C(D_T)$.
For a wave $v$ with speed $c$ and source $S$, denote its total incoming
flux by
\begin{equation}\label{sup:wp:system:a}
 |(cv)_{\mathrm{in}}|(t)
 =c(t,0)^+|v(t,0)|+c(t,L)^-|v(t,L)|,
 \qquad a^\pm=\max\{\pm a,0\}.
\end{equation}
For a speed of fixed sign, only the inflow endpoint contributes.
For $\nu\ge0$, set
\begin{equation}\label{sup:wp:system:b}
 \mathcal B_\nu(v;t)=\|v(0)\|_1+
 \int_0^t e^{\nu s}\bigl(
    \|S(s)\|_1+\nu\|v(s)\|_1+|(cv)_{\mathrm{in}}|(s)
 \bigr)\,\mathrm ds .
\end{equation}
In \eqref{wp:system} the triples $(v,c,S)$ are $(\phi,\lambda,F)$ and
$(\psi,\mu,G)$, respectively.
The following interaction estimate does not require any
boundary dissipativity condition. The incoming fluxes of
the two waves are retained on the right-hand side and
will be controlled by Lemma~\ref{lem:mass} after summing
over all characteristic families.

\begin{lemma}[Interaction of two waves]\label{lem:wavepair42}
Suppose that $\phi,\psi$ satisfy \eqref{wp:system}  and that,
for some constant $\sigma>0$,
\begin{equation}\label{wp:gap}
 \mu(t,x)-\lambda(t,x)\ge\sigma
 \qquad\text{for all }(t,x)\in D_T .
\end{equation}
Then, for every $\nu\ge0$,
\begin{equation}\label{wp:bound}
\displaystyle
 \sigma\int_0^T\!\!\int_0^L e^{2\nu t}|\phi(t,x)\psi(t,x)|\,\mathrm dx\,\mathrm dt
 \le \mathcal B_\nu(\phi;T)\,\mathcal B_\nu(\psi;T).
\end{equation}
\end{lemma}

\begin{proof}
Set \begin{equation}\label{sup:wp:bound:a}
h=e^{\nu t}|\phi|,\quad g=e^{\nu t}|\psi|.
\end{equation}
 The chain rule gives 
\begin{equation}\label{wp:abs}
 \begin{aligned}
  h_t+(\lambda h)_x&=f,
     & f&=e^{\nu t}\bigl(\operatorname{sgn}(\phi)F+\nu|\phi|\bigr),\\
  g_t+(\mu g)_x&=k,
     & k&=e^{\nu t}\bigl(\operatorname{sgn}(\psi)G+\nu|\psi|\bigr).
 \end{aligned}
\end{equation}
Put $A(t)=\mathcal B_\nu(\phi;t)$ and $B(t)=\mathcal B_\nu(\psi;t)$.
Both functions are nondecreasing, and
\begin{equation}\label{wp:rates}
 \|f(t)\|_1+|(\lambda h)_{\mathrm{in}}|(t)\le A'(t),\qquad
 \|k(t)\|_1+|(\mu g)_{\mathrm{in}}|(t)\le B'(t).
\end{equation}
Integrating the first equation in \eqref{wp:abs} over $J$, we find
\begin{equation}\label{sup:wp:rates:a}
 \begin{aligned}
 \frac{\mathrm d}{\mathrm dt}\int_J h\,\mathrm dx
  =(\lambda h)(t,0)-(\lambda h)(t,L)+\int_J f\,\mathrm dx \le |(\lambda h)_{\mathrm{in}}|(t)+\|f(t)\|_1\le A'(t).
 \end{aligned}
\end{equation}
Since $\int_J h(0,x)\,\mathrm dx=A(0)$,  it holds $\int_J h(t,x)\,\mathrm dx\le A(t) $ by integration in time.  The
same argument for $g$ yields
\begin{equation}\label{wp:masses}
 \int_J g(t,x)\,\mathrm dx\le B(t).
\end{equation}

Define
\begin{equation}\label{wp:potential}
 U(t,x)=\int_0^x g(t,y)\,\mathrm dy,\qquad
 Q(t)=\int_0^L h(t,x)U(t,x)\,\mathrm dx .
\end{equation}
It follows from \eqref{sup:wp:rates:a}--\eqref{wp:masses} that
\begin{equation}\label{wp:positive}
 0\le U(t,x)\le B(t),\qquad 0\le Q(t)\le A(t)B(t).
\end{equation}
Integrating the second equation in \eqref{wp:abs} over $[0,x]$ gives
\begin{equation}\label{sup:wp:positive:a}
 U_t(t,x)=(\mu g)(t,0)-(\mu g)(t,x)+\int_0^x k(t,y)\,\mathrm dy .
\end{equation}
Since $U_x=g$, the speed gap~\eqref{wp:gap} and \eqref{wp:rates} give
\begin{equation}\label{wp:primitive}
 \begin{aligned}
 U_t+\lambda U_x
 =(\mu g)(t,0)&-(\mu-\lambda)g+\int_0^x k(t,y)\,\mathrm dy\\
 &\le |(\mu g)_{\mathrm{in}}|(t)+\|k(t)\|_1-\sigma g
 \le B'(t)-\sigma g .
 \end{aligned}
\end{equation}

  Differentiating  $Q(t)$ defined in \eqref{wp:potential} 
  and integrating  by parts yields 
\begin{equation}\label{wp:Qprime}
 \begin{aligned}
 Q'(t)
 &=\int_J\bigl[-(\lambda h)_x U+fU+hU_t\bigr]\,\mathrm dx\\
 &=-\lambda hU\big|_{x=0}^{x=L}
   +\int_J h(U_t+\lambda U_x)\,\mathrm dx+\int_J fU\,\mathrm dx .
 \end{aligned}
\end{equation}
Since $U(t,0)=0$, the boundary term in \eqref{wp:Qprime} reduces to
\begin{equation}\label{sup:wp:Qprime:a}
 -\lambda hU\big|_{x=0}^{x=L}
 =-(\lambda h)(t,L)U(t,L)
 \le |(\lambda h)_{\mathrm{in}}|(t)B(t).
\end{equation}
For $\lambda<0<\mu$, both boundary contributions are nonnegative.
Using \eqref{wp:rates}, \eqref{wp:masses}, \eqref{wp:primitive} and $0\le U\le B$ in \eqref{wp:positive}, we obtain
\begin{equation}\label{wp:product}
 \begin{aligned}
 Q'(t)+\sigma\int_J hg\,\mathrm dx
 &\le B'(t)A(t)+B(t)\bigl(|(\lambda h)_{\mathrm{in}}|(t)+\|f(t)\|_1\bigr)\\
 &\le B'(t)A(t)+B(t)A'(t)=\frac{\mathrm d}{\mathrm dt}\bigl(A(t)B(t)\bigr).
 \end{aligned}
\end{equation}
Integrating \eqref{wp:product} over $[0,T]$ yields
\begin{equation}\label{sup:wp:product:a}
 Q(T)+\sigma\int_0^T\!\!\int_J hg\,\mathrm dx\,\mathrm dt
 \le Q(0)+A(T)B(T)-A(0)B(0).
\end{equation}
By \eqref{wp:positive}, $Q(0)\le A(0)B(0)$ and $Q(T)\ge0$.
Substituting $hg=e^{2\nu t}|\phi\psi|$ proves \eqref{wp:bound}.
\end{proof}

\section{\large Proof of \thref{th:low}}\label{sec:proofs}
Fix $0<T<T_{\max}$ and choose $r_0>0$ sufficiently small
such that \eqref{eq:speed} holds and
Lemmas~\ref{lem:boundary} and~\ref{lem:poincare} apply.
By the one-dimensional Sobolev inequality,
\begin{equation}\label{sup:start5:a}
 \|u_0\|_\infty
 \leq L^{-1}\|u_0\|_{L^1}+\|u_0'\|_{L^1}
 \leq (1+L^{-1})\varepsilon.
\end{equation}
Hence, for sufficiently small $\varepsilon_0$, we have
$\|u_0\|_\infty<r_0/2$. By continuity, there exists a maximal time $\tau\in(0,T]$
such that
\begin{equation}\label{eq:bootball}
 \sup_{0\leq t\leq\tau}\|u(t)\|_\infty\leq r_0.
\end{equation}
We shall derive the desired a priori estimates on $[0,\tau]$
and then show that $\tau=T$. All constants in the following
estimates are independent of $\tau$, $T$ and
$\|u_0'\|_\infty$.

From the wave decomposition formula
\eqref{eq:wave-conservative}, we have
\begin{equation}\label{sup:eq:bootball:a}
 \partial_t w_i+\partial_x(\lambda_i(u)w_i)=G_i,
 \qquad i\in\mathcal N,
\end{equation}
where, by \eqref{eq:Gamma-cancellation} and \eqref{eq:Gbound}, $G_i$   satisfies  
\begin{equation}\label{sup:eq:bootball:b}
 \sum_{i=1}^n|G_i|
 \leq C_G\sum_{j<k}|w_jw_k|.
\end{equation}
In view of \eqref{eq:speed} and the boundary dissipation
estimate \eqref{eq:total}, we can apply \lmref{lem:mass}
with
\begin{equation}\label{sup:balance-substitution}
 z_i=w_i,\qquad c_i=\lambda_i(u),\qquad f_i=G_i.
\end{equation}
Fix $0<\nu\leq\nu_*$ and set
\begin{equation}\label{sup:eq:bootball:c}
 \mathcal A_\nu(t):=\mathcal A_\nu(w;t)
 =W_0+\int_0^t e^{\nu s}\|G(s)\|_1\,\mathrm ds,
 \qquad W_0=\|w(0)\|_1.
\end{equation}
It follows from \eqref{SUmes} that, for any
$0\leq t\leq\tau$,
\begin{equation}\label{eq:mass}
 \begin{aligned}
 &e^{\nu t}E_w(t)
 +\int_0^t e^{\nu s}
 \left(\frac{\omega}{2}E_w(s)
 +\delta\mathcal D_w^\Oout(s)\right)\dd s\leq P^*\mathcal A_\nu(t).
 \end{aligned}
\end{equation}

Since $a_i\geq1$, it follows from \eqref{eq:total} that
\begin{equation}\label{sup:eq:mass:a}
 \sum_{i=1}^n|(q_i)_\I|
 \leq\mathcal D_w^\I
 \leq\theta\mathcal D_w^\Oout.
\end{equation}
Consequently, summing $\mathcal B_\nu(w_i;t)$ in \eqref{sup:wp:system:b} over
all characteristic families and using \eqref{eq:mass} and \eqref{sup:eq:mass:a},
we obtain
\begin{equation}\label{eq:sumB}
 \begin{aligned}
 \sum_{i=1}^n\mathcal B_\nu(w_i;t)
 &=\mathcal A_\nu(t)
 +\int_0^t e^{\nu s}
 \left(\nu\|w(s)\|_1+
 \sum_{i=1}^n|(q_i)_\I|(s)\right)\dd s\\
 &\leq\mathcal A_\nu(t)
 +\int_0^t e^{\nu s}
 \left(\nu E_w(s)
 +\theta\mathcal D_w^\Oout(s)\right)\dd s \leq C_B\mathcal A_\nu(t),
 \end{aligned}
\end{equation}
where
\begin{equation}\label{sup:bound-B-constant}
 C_B=1+P^*\max\left\{1,\frac{\theta}{\delta}\right\}.
\end{equation}
For each pair $j<k$, we apply \lmref{lem:wavepair42} (see \eqref{wp:bound})
with
\begin{equation}\label{sup:pair-substitution}
 \phi=w_j,\qquad \psi=w_k,\ 
 \lambda=\lambda_j(u),\  \mu=\lambda_k(u),
 \  F=G_j,\  G=G_k.
\end{equation}
Since $\lambda_k(u)-\lambda_j(u)\geq\sigma_0$
by \eqref{eq:speed}, we have
\begin{equation}\label{sup:eq:sumB:a}
 \sigma_0\int_0^t\!\!\int_J
 e^{2\nu s}|w_jw_k|\,\mathrm dx\,\mathrm ds
 \leq\mathcal B_\nu(w_j;t)\mathcal B_\nu(w_k;t).
\end{equation}
Summing over all pairs $j<k$ and using \eqref{eq:sumB},
we obtain
\begin{equation}\label{eq:pairs}
 \begin{aligned}
  \sigma_0\sum_{j<k}\int_0^t\!\!\int_J
 e^{2\nu s}|w_jw_k|\,\mathrm dx\,\mathrm ds &\leq\sum_{j<k}
 \mathcal B_\nu(w_j;t)\mathcal B_\nu(w_k;t)\\
 & \leq\frac12
 \left(\sum_{i=1}^n\mathcal B_\nu(w_i;t)\right)^2 \leq\frac12 C_B^2\mathcal A_\nu(t)^2.
 \end{aligned}
\end{equation}
Thanks to the cancellation property \eqref{eq:Gamma-cancellation},
the source terms $G_i$ involve only interactions between
distinct characteristic families.
Combining \eqref{eq:Gbound} and \eqref{eq:pairs}, we obtain
\begin{equation}\label{eq:Aquad}
 \begin{aligned}
 \mathcal A_\nu(t)
  =W_0+\int_0^t e^{\nu s}\|G(s)\|_1\,\mathrm ds &\leq W_0+C_G\sum_{j<k}\int_0^t\!\!\int_J
 e^{\nu s}|w_jw_k|\,\mathrm dx\,\mathrm ds\\
 &\leq W_0+C_0\mathcal A_\nu(t)^2,
 \end{aligned}
\end{equation}
where $C_0=C_GC_B^2/(2\sigma_0)>0$.
It follows from \eqref{sup:eq:speed:a}, \eqref{sup:start3:a} and \eqref{sup:eq:bootball:c} that  $
 W_0\leq C\|u_0'\|_{L^1}\leq C\varepsilon.$
Choose $\varepsilon_0$ sufficiently small such that
$4C_0W_0<1$.
In view of  $\mathcal A_\nu(0)=W_0$, a standard continuity
argument applied to \eqref{eq:Aquad} yields
\begin{equation}\label{eq:Asmall}
 \mathcal A_\nu(t)\leq2W_0,
 \qquad 0\leq t\leq\tau.
\end{equation}
Substituting \eqref{eq:Asmall} into \eqref{eq:pairs}
and \eqref{sw:final}, respectively, we obtain
\begin{equation}\label{eq:strongpair}
 \sum_{j<k}\int_0^\tau\!\!\int_J
 e^{2\nu t}|w_jw_k|\,\mathrm dx\,\mathrm dt
 \leq\frac{2C_B^2}{\sigma_0}W_0^2,
\end{equation}
\begin{equation}\label{eq:wtrace}
 \begin{aligned}
 &\sup_{0\leq t\leq\tau}e^{\nu t}\|w(t)\|_1 +\int_0^\tau e^{\nu t}
 \bigl(\|w(t)\|_1+\operatorname{Tr}w(t)\bigr)\dd t
 \leq CW_0.
 \end{aligned}
\end{equation}
In particular,
\begin{equation}\label{eq:wsmall}
 \|w(t)\|_1\leq CW_0e^{-\nu t},
 \qquad 0\leq t\leq\tau.
\end{equation}
By $u_x=\sum_{i=1}^n w_i r_i(u)$ in \eqref{sup:start3:a}, we have
$\|u_x(t)\|_{L^1}\leq\|w(t)\|_1$.
Applying \lmref{lem:poincare} and
\eqref{eq:wsmall}  gives 
\begin{equation}\label{eq:statesmall}
 \begin{aligned}
 \|u(t)\|_{W^{1,1}}+\|u(t)\|_\infty
  \leq C\|u_x(t)\|_{L^1} \leq C\|w(t)\|_1  \leq C\varepsilon e^{-\nu t}.
 \end{aligned}
\end{equation}
When $\varepsilon_0$ is sufficiently small, it holds   
\begin{equation}\label{sup:eq:statesmall:a}
 \sup_{0\leq t\leq\tau}\|u(t)\|_\infty
 \leq\frac{r_0}{2}.
\end{equation}
By continuity and the maximality of $\tau$ in \eqref{eq:bootball}, we conclude
that $\tau=T$.
Consequently, \eqref{eq:statesmall} and
\eqref{eq:strongpair} yield \eqref{eq:low} and
\eqref{eq:quad}, respectively. All constants are independent of $T$ and
$\|u_0'\|_\infty$.
This completes the proof of \thref{th:low}.
\hfill$\square$

\section{ \large Proof of \thref{th:global}}
Fix $0<T<T_{\max}$ and take $\varepsilon_1\le\varepsilon_0$.
By \thref{th:low} there is $\nu_0>0$ such that
\begin{equation}\label{gxp:low}
 \|u(t)\|_{W^{1,1}}+\|u(t)\|_\infty
 \le C\varepsilon e^{-\nu_0t},  \quad 0\le t\le T, 
\end{equation}
\begin{equation}\label{gxp:small}
 |u(t,x)|\le r_0/2,\qquad(t,x)\in D_T.
\end{equation}
Consequently, \eqref{eq:speed} holds throughout $D_T$.  We divide the proof of \thref{th:global} into three steps.
First, we estimate the integral of $|w_p|$ along the
characteristics of all other families.
Next, we exploit \eqref{A_3} to eliminate the contribution
of the outgoing $p$th wave to the incoming boundary fluxes.
Finally, we derive exponential decay estimates for the
gradients and establish global existence by a continuation
argument.

\begin{lemma}
\label{gxp:trace}
Under the assumptions of \thref{th:low}, let
$i\in\mathcal G$ and let $x=X_i(t)$ be any $i$th
characteristic segment in $D_T$ satisfying
\begin{equation}\label{sup:gxp:small:a}
 \frac{\mathrm dX_i(t)}{\mathrm dt}
 =\lambda_i(u(t,X_i(t))),
 \qquad t_1\leq t\leq t_2.
\end{equation}
Then
\begin{equation}\label{gxp:cross}
 \int_{t_1}^{t_2}|w_p(t,X_i(t))|\,\mathrm dt
 \leq C\varepsilon.
\end{equation}
The constant $C$ is independent of $T$, $M$ and the
choice of the characteristic segment.
\end{lemma}

\begin{proof}
By \eqref{eq:Gbound}, \eqref{eq:quad} and
$W_0\leq C\varepsilon$, we have
\begin{equation}\label{gxp:source}
 \begin{aligned}
 \int_0^T\|G(t)\|_1\,\mathrm dt
 &\leq C\sum_{j<k}\int_0^T\!\!\int_J
 |w_jw_k|\,\mathrm dx\,\mathrm dt\leq CW_0^2\leq C\varepsilon^2.
 \end{aligned}
\end{equation}
Moreover, it follows directly from \eqref{eq:wtrace} that
\begin{equation}\label{gxp:tr}
 \sup_{0\leq t\leq T}\|w(t)\|_1
 +\int_0^T\operatorname{Tr}w(t)\,\mathrm dt
 \leq C\varepsilon.
\end{equation}
For simplicity, we write
$\lambda_j(t,x)=\lambda_j(u(t,x))$.
Setting $h=|w_p|$ and $F=\operatorname{sgn}(w_p)G_p$,
we deduce from \eqref{eq:wave-conservative} that
\begin{equation}\label{gxp:abs}
 \partial_t h+\partial_x(\lambda_ph)=F
 \quad\text{ in }D_T.
\end{equation}
Integrating \eqref{gxp:abs} over the moving interval
$[0,X_i(t)]$ and using the Leibniz formula, we obtain
\begin{equation}\label{gxp:move}
 \begin{aligned}
 \frac{\mathrm d}{\mathrm dt}
 \int_0^{X_i(t)}h(t,x)\,\mathrm dx
 &=\int_0^{X_i(t)}\partial_t h(t,x)\,\mathrm dx
   +X_i'(t)h(t,X_i(t))\\
 &=(\lambda_ph)(t,0)
   -\bigl((\lambda_p-\lambda_i)h\bigr)(t,X_i(t))+\int_0^{X_i(t)}F(t,x)\,\mathrm dx.
 \end{aligned}
\end{equation}
Integrating \eqref{gxp:move} over $[t_1,t_2]$ gives
\begin{equation}\label{gxp:left}
 \begin{aligned}
 \int_{t_1}^{t_2}
 \bigl((\lambda_p-\lambda_i)h\bigr)(t,X_i(t))
 \,\mathrm dt&=\int_0^{X_i(t_1)}h(t_1,x)\,\mathrm dx
 -\int_0^{X_i(t_2)}h(t_2,x)\,\mathrm dx\\
 &\qquad+\int_{t_1}^{t_2}(\lambda_ph)(t,0)
 \,\mathrm dt
 +\int_{t_1}^{t_2}\!\!\int_0^{X_i(t)}
 F(t,x)\,\mathrm dx\,\mathrm dt.
 \end{aligned}
\end{equation}
Since $i\neq p$,  
$\lambda_p-\lambda_i$ has a fixed sign and
$|\lambda_p-\lambda_i|\geq\sigma_0$ by \eqref{eq:speed}.
Taking absolute values in \eqref{gxp:left} and using
\eqref{gxp:source} and \eqref{gxp:tr}, we obtain
\begin{equation}\label{gxp:right}
 \begin{aligned}
  \sigma_0\int_{t_1}^{t_2}
 |w_p(t,X_i(t))|\,\mathrm dt& \leq
 \left|\int_{t_1}^{t_2}
 \bigl((\lambda_p-\lambda_i)h\bigr)(t,X_i(t))
 \,\mathrm dt\right|\\
 &\leq
 2\sup_{0\leq t\leq T}\|w(t)\|_1
 +\lambda^*\int_0^T|w_p(t,0)|\,\mathrm dt
 +\int_0^T\|G_p(t)\|_1\,\mathrm dt\\
 & \leq C\varepsilon+C\varepsilon^2
 \leq C\varepsilon.
 \end{aligned}
\end{equation}
This proves \eqref{gxp:cross}.
\end{proof}

Recall that the characteristic families with negative
speeds are outgoing at $x=0$ and incoming at $x=L$,
while those with positive speeds propagate in the
opposite direction. Accordingly, we write
\begin{equation}\label{sup:gxp:right:a}
 q_{\mathrm{in}}(t)
 =\binom{q_-(t,L)}{q_+(t,0)},\qquad
 q_{\mathrm{out}}(t)
 =\binom{q_-(t,0)}{q_+(t,L)}.
\end{equation}
The following lemma shows that, under the tangency
condition~\eqref{A_3}, all incoming fluxes can be controlled
by the outgoing fluxes of the characteristic families
other than the $p$th family.

\begin{lemma}
\label{gxp:boundarylemma}
Assume that \eqref{A_1} and \eqref{A_3} hold.
Then there exist positive weights $d_i\geq1$,
$i\in\mathcal N$, and a constant $\kappa\in(0,1)$
such that, for sufficiently small $r_0>0$, every classical
solution $u$ satisfying $\|u\|_{L^\infty(D_T)}\leq r_0$
obeys
\begin{equation}\label{gxp:incoming}
 \max_{i\in\mathcal N}
 \frac{|(q_i)_{\mathrm{in}}(t)|}{d_i}
 \leq\kappa
 \max_{j\in\mathcal G}
 \frac{|(q_j)_{\mathrm{out}}(t)|}{d_j},
 \qquad 0\leq t\leq T.
\end{equation}
The weights $d_i$ and the constant $\kappa$ are independent
of both $T$ and the particular solution under consideration.
\end{lemma}

\begin{proof}
Recall from \eqref{eq:matrix}--\eqref{eq:matrixblocks}
that
\begin{equation}\label{gxp:block}
 q_{\mathrm{in}}(t)=\mathcal K(t)q_{\mathrm{out}}(t),
 \qquad
 \mathcal K(t)=
 \begin{pmatrix}
 0 & K_-(u(t,L))\\
 K_+(u(t,0)) & 0
 \end{pmatrix}.
\end{equation}
By \eqref{A_1}, the   series
\begin{equation}\label{sup:gxp:block:a}
 d:=(I-|K|)^{-1}\mathbf 1
 =\sum_{k=0}^{\infty}|K|^k\mathbf 1
\end{equation}
converges, where $\mathbf 1=(1,\ldots,1)^T$.
Since the first term of the series is $\mathbf 1$ and
all remaining terms are nonnegative, we have
$d_i\geq1$ for all $i\in\mathcal N$.
Moreover,
\begin{equation}\label{sup:gxp:block:b}
 |K|d=d-\mathbf 1\leq\kappa_0d,
 \qquad
 \kappa_0:=\max_{i\in\mathcal N}
 \left(1-\frac{1}{d_i}\right)<1.
\end{equation}
Here and below, vector inequalities are understood
componentwise. Fix $\kappa\in(\kappa_0,1)$. Since
\begin{equation}\label{sup:gxp:block:c}
 K_+(0)=\nabla_{v_-}H_+(0),\qquad
 K_-(0)=\nabla_{v_+}H_-(0),
\end{equation}
it follows by continuity that, for sufficiently small
$r_0>0$,
\begin{equation}\label{gxp:K}
 |\mathcal K(t)|d\leq\kappa d,
 \qquad 0\leq t\leq T.
\end{equation}
Let $e_p$ denote the $p$th coordinate vector in
$\mathbb R^m$. Since $B^0(u(t,0))=0$, it follows from
\eqref{eq:Kplus} and \eqref{A_3} that, at $u=u(t,0)$,
\begin{equation}\label{sup:gxp:K:a}
 \begin{aligned}
 K_+(u)e_p
 &=-\bigl(\nabla_u B^0(u)R_+(u)\bigr)^{-1}
 \nabla_u B^0(u)R_-(u)e_p\\
 &=-\bigl(\nabla_u B^0(u)R_+(u)\bigr)^{-1}
 \nabla_u B^0(u)r_p(u)=0.
 \end{aligned}
\end{equation}
Since $p\leq m$, the block structure of $\mathcal K(t)$ in \eqref{gxp:block}
implies that its entire $p$th column vanishes, namely,
\begin{equation}\label{gxp:column}
 \mathcal K_{ip}(t)=0,
 \qquad i\in\mathcal N,\quad 0\leq t\leq T.
\end{equation}
Consequently, by \eqref{gxp:block}, \eqref{gxp:K}
and \eqref{gxp:column}, for every $i\in\mathcal N$,
\begin{equation}\label{sup:gxp:column:a}
 \begin{aligned}
 \frac{|(q_i)_{\mathrm{in}}(t)|}{d_i}
 &\leq\frac{1}{d_i}
 \sum_{j\in\mathcal G}
 |\mathcal K_{ij}(t)|\,|(q_j)_{\mathrm{out}}(t)|\\
 &\leq\frac{1}{d_i}
 \sum_{j\in\mathcal G}|\mathcal K_{ij}(t)|d_j
 \max_{j\in\mathcal G}
 \frac{|(q_j)_{\mathrm{out}}(t)|}{d_j}\\
 &\leq\frac{(|\mathcal K(t)|d)_i}{d_i}
 \max_{j\in\mathcal G}
 \frac{|(q_j)_{\mathrm{out}}(t)|}{d_j}\\
 &\leq\kappa\max_{j\in\mathcal G}
 \frac{|(q_j)_{\mathrm{out}}(t)|}{d_j}.
 \end{aligned}
\end{equation}
Taking the maximum over $i\in\mathcal N$ completes
the proof.
\end{proof}

\begin{remark}
While Lemma~\ref{lem:boundary} uses the weights
$a=(I-|K|^T)^{-1}\mathbf 1$ to control the total boundary
flux, Lemma~\ref{gxp:boundarylemma} uses the weights
$d=(I-|K|)^{-1}\mathbf 1$ to control the maximum
of the incoming fluxes.
In particular, the absence of $(q_p)_{\mathrm{out}}$
on the right-hand side of \eqref{gxp:incoming} is crucial
for obtaining uniform gradient estimates for the remaining
characteristic families independently of $M$.
\end{remark}
      
\begin{lemma} \label{lem:grad}
Assume that \eqref{A_1}, \eqref{A_2} and \eqref{A_3} hold.
Then there exist positive constants $\varepsilon_1$, $C$ and $\nu$,
independent of $T$ and $M$, such that, for any compatible initial
data satisfying \eqref{eq:small}, the corresponding classical
solution satisfies, for every $0<T<T_{\max}$,
\begin{equation}\label{eq:Wpeak}
 \begin{aligned}
 W_\infty^{\mathcal G}(T)
 &:=\max_{i\in\mathcal G}\sup_{0\le t\le T}
 e^{\nu t}\|w_i(t)\|_{L^\infty}
 \le Cg_0,\\
 W_\infty^p(T)
 &:=\sup_{0\le t\le T}
 e^{\nu t}\|w_p(t)\|_{L^\infty}
 \le C(M+g_0).
 \end{aligned}
\end{equation}
The first estimate remains valid without the linear degeneracy
condition \eqref{A_2}.
\end{lemma}
\begin{proof}
 Let \begin{equation}\label{sup:eq:Wpeak:a}
g(t,x)=\max_{i\in\mathcal G}|w_i(t,x)|.
\end{equation}
  By \eqref{eq:qflow}, we have
\begin{equation}\label{sup:eq:Wpeak:b}
 \frac{\mathrm d}{\mathrm d_i t}q_i=F_i(u,q).
\end{equation}
Each product in $G_i=\sum_{j\ne k}\Gamma_{ijk}(u)w_jw_k$ (see \eqref{eq:Gamma-cancellation}) involves
two distinct families, so at least
one factor is bounded by $g$. Using $|w_i|\le g$ for $i\in\mathcal G$
and $|q_k|\le\lambda^*|w_k|$ in \eqref{eq:qflow}, we find
\begin{equation}\label{pff:F}
 |F_i(u,q)|\le Cg^2+Cg|w_p|,\qquad i\in\mathcal G .
\end{equation}
Since each characteristic speed has a fixed sign and
$|\lambda_i(u)|\ge\lambda_*>0$ by \eqref{eq:speed}, the time required for a
characteristic to travel across the interval $[0,L]$
is at most
$T_*=\frac{L}{\lambda_*}.$ Let $d_i\ge1$ and $\kappa\in(0,1)$ be the weights
and contraction constant from \lmref{gxp:boundarylemma}.
With $\nu_0$ the decay rate in \thref{th:low} (see \eqref{gxp:low}), choose $\nu$ so that
\begin{equation}\label{pff:rate}
 0<\nu\le\nu_0,\qquad \kappa_1:=\kappa e^{\nu T_*}<1 .
\end{equation}
For $0\le\tau\le T$, set
\begin{equation}\label{pff:Y}
 Y(\tau)=\max_{i\in\mathcal G}\sup_{(t,x)\in D_\tau}
             e^{\nu t}\frac{|q_i(t,x)|}{d_i}.
\end{equation}
Since $|\lambda_i|\ge\lambda_*$, we have
\begin{equation}\label{pff:g}
 g(t,x)\le\frac{\max_i d_i}{\lambda_*}e^{-\nu t}Y(\tau),
 \qquad (t,x)\in D_\tau .
\end{equation}
Fix $i\in\mathcal G$ and $(t,x)\in D_\tau$. Trace the characteristic
$X_i(s)=X_i(s;t,x)$ with $X_i(t)=x$ backwards to its first contact
with the initial line or the inflow boundary at time $t_i$.
Then $0\le t-t_i\le T_*$. Integrating \eqref{eq:qflow} along this
characteristic and using \eqref{pff:F}, we obtain
\begin{equation}\label{pff:split}
\begin{aligned}
 e^{\nu t}\frac{|q_i(t,x)|}{d_i}
 &\le e^{\nu t}\frac{|q_i(t_i,X_i(t_i))|}{d_i}
       +Ce^{\nu t}\int_{t_i}^t g^2(s,X_i(s))\,\mathrm ds\\
 &\quad+Ce^{\nu t}\int_{t_i}^t
      g(s,X_i(s))|w_p(s,X_i(s))|\,\mathrm ds\\
 &=:I_1+I_2+I_3.
\end{aligned}
\end{equation}

If $t_i=0$, then $I_1\le e^{\nu T_*}\lambda^* g_0$. If $t_i>0$,
the tangency condition \eqref{A_3} removes the outgoing $p$th component from
the boundary relation. Thus \eqref{gxp:incoming} together with \eqref{pff:rate} gives
\begin{equation}\label{sup:pff:split:a}
 I_1\le\kappa e^{\nu(t-t_i)}
       \max_{j\in\mathcal G}
       \frac{e^{\nu t_i}|(q_j)_{\mathrm{out}}(t_i)|}{d_j}
 \le\kappa_1Y(\tau).
\end{equation}
Here $(q_j)_{\mathrm{out}}$ is the trace at $x=0$ for $j\le m$
and at $x=L$ for $j>m$. In both cases,
\begin{equation}\label{pff:I1}
 I_1\le Cg_0+\kappa_1Y(\tau).
\end{equation}

By \eqref{pff:g} and the travel time bound,
\begin{equation}\label{pff:I2}
 I_2\le CY(\tau)^2\int_{t_i}^t e^{\nu(t-s)}e^{-\nu s}\,\mathrm ds
 \le Ce^{\nu T_*}T_*Y(\tau)^2\le CY(\tau)^2 .
\end{equation}

Since $i\ne p$, \lmref{gxp:trace} (see \eqref{gxp:cross}) gives
\begin{equation}\label{sup:pff:I2:a}
\int_{t_i}^t|w_p(s,X_i(s))|\,\mathrm ds\le C\varepsilon.
\end{equation}
Combining this with \eqref{pff:g}, we find
\begin{equation}\label{pff:I3}
 \begin{aligned}
 I_3&\le CY(\tau)\int_{t_i}^t
          e^{\nu(t-s)}|w_p(s,X_i(s))|\,\mathrm ds\le Ce^{\nu T_*}Y(\tau)\int_{t_i}^t|w_p(s,X_i(s))|\,\mathrm ds
     \le C\varepsilon Y(\tau).
 \end{aligned}
\end{equation}

Substituting \eqref{pff:I1}--\eqref{pff:I3} into \eqref{pff:split}
and taking the supremum over $D_\tau$ and $i\in\mathcal G$, we obtain
\begin{equation}\label{pff:boot}
 Y(\tau)\le Cg_0+\kappa_1Y(\tau)+CY(\tau)^2+C\varepsilon Y(\tau).
\end{equation}
The integral along the $i$th characteristic in \eqref{pff:I3} is
crucial here. It keeps the coefficient of $Y(\tau)$ independent of
the initial peak $M$.

By \eqref{pff:rate}, we may choose $\varepsilon$ sufficiently small
that $C\varepsilon\le(1-\kappa_1)/2$. The above inequality~\eqref{pff:boot}  gives
\begin{equation}\label{pff:quadratic}
 Y(\tau)\le C_1g_0+C_2Y(\tau)^2,\qquad 0\le\tau\le T,
\end{equation}
where $C_1,C_2>0$ are independent of $T$ and $M$.  It follows  from \eqref{pff:g} and \eqref{pff:quadratic} that 
\begin{equation}\label{pff:gfinal}
 \displaystyle
 \max_{i\in\mathcal G}\|w_i(t)\|_{L^\infty}
    \le Cg_0 e^{-\nu t},\qquad 0\le t\le T.
\end{equation}
 By \eqref{decow} and \eqref{sup:eq:gamma:self},
\begin{equation}\label{sup:pff:gfinal:a}
 \frac{\mathrm d}{\mathrm d_p t}w_p=\sum_{j,k=1}^n\gamma_{pjk}(u)w_jw_k,\qquad
 \gamma_{ppp}(u)=-\nabla_u\lambda_p(u)r_p(u).
\end{equation}
Condition \eqref{A_2} gives $\gamma_{ppp}\equiv0$. Every remaining product
contains a factor from a family in $\mathcal G$, and hence
\begin{equation}\label{pff:pineq}
 \left|\frac{\mathrm d}{\mathrm d_p t}w_p\right|\le Cg|w_p|+Cg^2.
\end{equation}
Using \eqref{pff:pineq} and \eqref{pff:gfinal}, we deduce that
\begin{equation}\label{pff:plinear}
 \left|\frac{\mathrm d}{\mathrm d_p t}w_p\right|\le Cg_0e^{-\nu t}|w_p|+Cg_0^2e^{-2\nu t}.
\end{equation}
In particular, the equation for the possibly large gradient is now
controlled by a linear differential inequality along each $p$th
characteristic.

For $(t,x)\in D_T$, trace $X_p(s)$ backwards from $X_p(t)=x$ to
its first contact with $t=0$ or the inflow boundary $x=L$ at time
$t_p$. Gronwall's inequality applied to \eqref{pff:plinear} gives
\begin{equation}\label{pff:gronwall}
\begin{aligned}
 |w_p(t,x)|
 &\le\left(|w_p(t_p,X_p(t_p))|
        +Cg_0^2\int_{t_p}^t e^{-2\nu s}\,\mathrm ds\right) 
       \exp\left(Cg_0\int_{t_p}^t e^{-\nu s}\,\mathrm ds\right).
\end{aligned}
\end{equation}
Since $t-t_p\le T_*$ and $g_0\le1$, the exponential factor is bounded
by $e^{Cg_0T_*}\le C$, while
\begin{equation}\label{sup:pff:gronwall:a}
 \int_{t_p}^t e^{-2\nu s}\,\mathrm ds
 \le T_*e^{2\nu T_*}e^{-2\nu t}.
\end{equation}
Consequently,
\begin{equation}\label{pff:pfoot}
 |w_p(t,x)|\le C|w_p(t_p,X_p(t_p))|+Cg_0^2 e^{-2\nu t}.
\end{equation}

Case 1. The characteristic meets the initial line. 
If $t_p=0$, then $t\le T_*$. Thus
\begin{equation}\label{pff:pinitial}
 |w_p(0,X_p(0))|\le M\le e^{\nu T_*}Me^{-\nu t}\le CMe^{-\nu t}.
\end{equation}

Case 2. The characteristic meets the inflow boundary.
If $t_p>0$, then $X_p(t_p)=L$. Since $p\le m$, the relation~\eqref{eq:right}
$q_-(t_p,L)=K_-(u(t_p,L))q_+(t_p,L)$ involves only indices
$j>m$ on the right. All of them belong to $\mathcal G$. The uniform
speed bounds~\eqref{eq:speed}, boundedness of $K_-$ and \eqref{pff:gfinal} give
\begin{equation}\label{pff:pinflow}
 \begin{aligned}
 |w_p(t_p,L)|
 &\le C\max_{j>m}|w_j(t_p,L)|\le Cg_0 e^{-\nu t_p}\le Ce^{\nu T_*}g_0 e^{-\nu t}
 \le Cg_0 e^{-\nu t}.
 \end{aligned}
\end{equation}

Combining \eqref{pff:pfoot}--\eqref{pff:pinflow} and using $g_0\le1$,
we obtain
\begin{equation}\label{pff:pfinal}
  \displaystyle
 \|w_p(t)\|_{L^\infty}\le C(M+g_0)e^{-\nu t},\qquad 0\le t\le T.
\end{equation}
For $t>T_*$, we necessarily have $t_p\ge t-T_*>0$. Only Case~2
occurs, so \eqref{pff:pfoot} and \eqref{pff:pinflow} yield
\begin{equation}\label{pff:pafter}
 \|w_p(t)\|_{L^\infty}\le Cg_0e^{-\nu t},\qquad T_*<t\le T .
\end{equation}

\medskip
\noindent
Equations \eqref{pff:gfinal} and \eqref{pff:pfinal} give
\eqref{eq:Wpeak}, after multiplication by $e^{\nu t}$ and taking
the supremum in time.
\end{proof}

  \begin{proof}[Proof of \thref{th:global}]
Fix $0<T<T_{\max}$. By the decomposition formulas
\begin{equation}\label{sup:pff:pafter:a}
 u_x=\sum_{i=1}^n w_i r_i(u),\qquad
 u_t=-\sum_{i=1}^n\lambda_i(u)w_i r_i(u),
\end{equation}
together with \eqref{eq:speed} and \lmref{lem:grad},
we obtain
\begin{equation}\label{pff:Du}
 \|u_x(t)\|_{L^\infty}+\|u_t(t)\|_{L^\infty}
 \le C(M+g_0)e^{-\nu t},\qquad 0\le t\le T.
\end{equation}
On the other hand, by \thref{th:low}, taking $\varepsilon_1$
sufficiently small, we have
\begin{equation}\label{pff:state}
 \|u(t)\|_{L^\infty}
 \le C\varepsilon e^{-\nu_0t}
 \le \frac{r_0}{2},\qquad 0\le t\le T.
\end{equation}
Since $T<T_{\max}$ is arbitrary and the above estimates~\eqref{pff:Du} and~\eqref{pff:state}
are independent of $T$, it follows that
\begin{equation}\label{pff:uniform}
 \sup_{0\le t<T_{\max}}\|u(t)\|_{C^1(J)}
 \le C(\varepsilon+g_0+M)<\infty.
\end{equation}
Thus, the solution remains in a compact subset of $\Omega$
and its first-order derivatives remain uniformly bounded
throughout its lifespan. By the continuation criterion for
classical solutions, we conclude that $T_{\max}=\infty$.
Uniqueness follows from the local uniqueness theorem.
Consequently, the estimates in \thref{th:low} hold globally,
and \eqref{eq:gg} and \eqref{eq:pp} follow directly from
\lmref{lem:grad}.
Moreover, combining \eqref{pff:gfinal} and \eqref{pff:pafter},
we obtain the improved decay estimate
\begin{equation}\label{pff:after}
 \|u_x(t)\|_{L^\infty}+\|u_t(t)\|_{L^\infty}
 \le Cg_0e^{-\nu t},\qquad t>T_*,
\end{equation}
where $T_*=L/\lambda_*$. In particular, this estimate is
independent of the initial gradient magnitude $M$ in the
$p$th characteristic family.
\end{proof}

\section{\large Applications to physical models}\label{sec:applications}
In this section, we apply Theorem~\ref*{th:global} to several
physical models, including the full Euler equations, the thermal
shallow water equations, and the Aw--Rascle--Zhang traffic flow
model. All three systems have exactly one linearly degenerate
characteristic field with speed $v$, while all other characteristic
fields are genuinely nonlinear. For sufficiently small $W^{1,1}$
initial perturbations, the initial entropy gradient in Euler flow
and the initial temperature gradient in shallow water may be
arbitrarily large in $L^\infty$, provided that the initial pressure
and velocity gradients are uniformly small. In the traffic flow
model, the initial density gradient may likewise be arbitrarily
large in $L^\infty$ if the initial speed gradient is uniformly small.
 To verify the assumptions of Theorem~\ref{th:global},
we first make a few preliminary remarks and carry out
some preparatory calculations.

Let $X$ denote the physical state, $U=U(X)$ a smooth local change of
coordinates and $u\stackrel{\mathrm{def}}{=}U-\bar U$, where $\bar U$ denote an constant equilibrium state. 
  Write $\Phi^b(u)=0$ for the physical boundary conditions at
$x=b$ ($b=0,L$). Recall that   $\nabla v_i(0)=l_i(0)$ for
$v_i=l_i(u)u(i\in \mathcal N)$, the Jacobian of $u$ with respect to $(v_-,v_+)$ at
equilibrium is $(R_-(0),R_+(0))$. If $\nabla\Phi^0(0)R_+(0)$ and
$\nabla\Phi^L(0)R_-(0)$ are invertible, then we obtain \textup{(\ref*{eq:boundary})} by  the implicit function theorem.
  By  \textup{(\ref*{eq:Kplus})} and \textup{(\ref*{eq:Kminus})},
\begin{equation}\label{sup:start7:a}
 K=\begin{pmatrix}0&K_-(0)\\ K_+(0)&0\end{pmatrix}
\end{equation}
with
\begin{equation*}
 K_+(0)=-\bigl(\nabla\Phi^0(0)R_+(0)\bigr)^{-1}
                  \nabla\Phi^0(0)R_-(0), \ 
 K_-(0)=-\bigl(\nabla\Phi^L(0)R_-(0)\bigr)^{-1}
                  \nabla\Phi^L(0)R_+(0).
\end{equation*}
Here, we note that at each endpoint, the compatibility conditions  mean $\Phi^b(u_0(b))=0$ and
$\nabla\Phi^b(u_0(b))A(u_0(b))u_0'(b)=0$.

 \subsection*{Example 7.1.~~ Nonisentropic Euler flow}\label{app:euler}
For a polytropic gas with density $\rho>0$, velocity $v$ and specific entropy $S$,
the one-dimensional Euler equations read
\begin{equation}\label{app:gas}
 \begin{cases}
 P_t+vP_x+\gamma Pv_x=0,\\
 v_t+vv_x+P_x/\rho=0,\\
 S_t+vS_x=0,
 \end{cases}
 \qquad P=A_0 e^{S/c_v}\rho^\gamma,\quad A_0,c_v>0,\quad\gamma>1.
\end{equation}
Let $X=(\rho,v,S)^T$ and $c=\sqrt{\gamma P/\rho}$. Fix a constant state
$\bar X$ with $\bar\rho>0$ and $0<\bar v<\bar c$. We prescribe the inlet entropy
and stagnation enthalpy and the outlet pressure
\cite{DarmofalMoinierGiles2000}
\begin{equation}\label{app:gasbc}
 \begin{cases}
 x=0:\quad S=\bar S,\quad\mathcal H=\bar{\mathcal H},\\
 x=L:\quad P=\bar P,
 \end{cases}
 \qquad \mathcal H\stackrel{\mathrm{def}}{=}
 \frac{v^2}{2}+\frac{\gamma P}{(\gamma-1)\rho}.
\end{equation}
In the variables $U=(P,v,S)^T$, the coefficient matrix and its eigenvalues near $\bar X$ are
\begin{equation}\label{sup:app:eulA}
 A=\begin{pmatrix}v&\rho c^2&0\\1/\rho&v&0\\0&0&v\end{pmatrix},
 \qquad \lambda_1=v-c<0<\lambda_2=v<\lambda_3=v+c.
\end{equation}
With $Z=\rho c$ and $d=\sqrt{1+Z^2}$, the unit right eigenvectors are
\begin{equation}\label{sup:app:eulR}
 r_1=d^{-1}(-Z,1,0)^T,\qquad r_2=(0,0,1)^T,\qquad r_3=d^{-1}(Z,1,0)^T.
\end{equation}
Since $c_P=(\gamma-1)/(2Z)$ at fixed $S$, we have
\begin{equation}\label{sup:app:eul34}
 \nabla\lambda_i\,r_i=\frac{\gamma+1}{2d}>0\quad(i=1,3),\qquad
 \nabla\lambda_2\,r_2=\nabla(P-\bar P)\,r_2=0 .
\end{equation}
Thus \eqref{A_2} and \eqref{A_3} hold for $p=2$, with outflow at $x=L$.
At $x=0$, $S_t=0$ and $\mathcal H_P=1/\rho$ at fixed $S$. Using $U_t=-\sum_i q_i r_i$ gives
\begin{equation}\label{sup:app:eulinc}
 q_2=0,\qquad 0=\mathcal H_t=\frac{P_t}{\rho}+vv_t
  =-\frac{(v-c)q_1+(v+c)q_3}{d}.
\end{equation}
At the outlet, $\Phi^L=P-\bar P$, so
\begin{equation}\label{sup:app:enthalpy}
 (\nabla\Phi^L)(r_1,r_2,r_3)=\frac Zd(-1,0,1),\qquad
 0=P_t=\frac Zd(q_1-q_3).
\end{equation}
These relations determine the incoming fluxes uniquely. At equilibrium,
\begin{equation}\label{app:gasgain}
 K_+(0)=\binom{0}{k},\qquad K_-(0)=(0,1),\qquad
 k\stackrel{\mathrm{def}}{=}\frac{\bar c-\bar v}{\bar c+\bar v}\in(0,1).
\end{equation}
Hence \eqref{A_1} follows from
\begin{equation}\label{sup:app:eulK}
 K=\begin{pmatrix}0&0&1\\0&0&0\\k&0&0\end{pmatrix},
 \qquad |K|^2=\operatorname{diag}(k,0,k),\qquad \rho(|K|)=\sqrt k<1.
\end{equation}
Write $E_X(t)\stackrel{\mathrm{def}}{=}\|X(t)-\bar X\|_{W^{1,1}}+\|X(t)-\bar X\|_\infty$,
$G(t)\stackrel{\mathrm{def}}{=}\|P_x(t)\|_\infty+\|v_x(t)\|_\infty$ and
$G_0\stackrel{\mathrm{def}}{=}G(0)$.

\begin{theorem}[Nonisentropic Euler flow]\label{th:gas}
There exist $r,\varepsilon,C,\nu>0$ such that any compatible $C^1$ data
$X_0=(\rho_0,v_0,S_0)^T$ with
\begin{equation}\label{sup:app:gasdata}
 \|X_0-\bar X\|_\infty\le r,\qquad
 G_0+\|S_0'\|_{L^1}\le\varepsilon,\qquad P_0=A_0 e^{S_0/c_v}\rho_0^\gamma,
\end{equation}
yield a unique global $C^1$ solution of \eqref{app:gas}--\eqref{app:gasbc}
with $\rho>0$ and $0<v<c$. For all $t\ge0$,
\begin{equation}\label{app:est}
 E_X(t)\le Ce^{-\nu t}\|X_0'\|_{L^1},\qquad G(t)\le Ce^{-\nu t}G_0.
\end{equation}
Moreover, $\|\rho_x(t)\|_\infty+\|S_x(t)\|_\infty
\le Ce^{-\nu t}(\|S_0'\|_\infty+G_0)$.
All four constants are independent of $\|S_0'\|_\infty$, which may be arbitrarily large.
\end{theorem}
\begin{proof}
By \eqref{sup:app:eulR},
\begin{equation}\label{sup:app:gaswaves}
 w_1=\tfrac d2(v_x-P_x/Z),\qquad w_2=S_x,\qquad
 w_3=\tfrac d2(v_x+P_x/Z).
\end{equation}
Near $\bar X$, $G(t)$ is equivalent to $\max_{i\in\{1,3\}}\|w_i(t)\|_\infty$ and $M=\|S_0'\|_\infty$.
By Lemma~\ref{lem:poincare},
$\|u_0\|_{W^{1,1}}+g_0\le C(G_0+\|S_0'\|_{L^1})$.
Thus Theorem~\ref{th:global} applies with $p=2$ after replacing $x$ by $L-x$
and interchanging families $1$ and $3$. Since $P_\rho=c^2>0$, the change
$X\mapsto U$ is locally invertible and $\|u_0\|_{W^{1,1}}\le C\|X_0'\|_{L^1}$.
This gives \eqref{app:est}. The last bound follows from $w_2=S_x$ and
$\rho_x=P_x/c^2-\rho S_x/(\gamma c_v)$.
\end{proof}
If $P_0=\bar P$ and $v_0=\bar v$, both acoustic waves vanish initially,
while $\rho_0'/\rho_0=-S_0'/(\gamma c_v)$ allows large density and entropy gradients.

\subsection*{Example 7.2.~~Thermal shallow water}\label{app:ripa}
The flat-bottom Ripa model \cite{ChertockKurganovLiu2014,RehmanAliQamar2018}
for the water depth $h$, velocity $v$ and temperature parameter $\Theta$ reads
\begin{equation}\label{app:shallow}
 \begin{cases}
 h_t+(hv)_x=0,\\
 (hv)_t+(hv^2+P)_x=0,\\
 \Theta_t+v\Theta_x=0,
 \end{cases}
 \qquad P\stackrel{\mathrm{def}}{=}\tfrac12 gh^2\Theta,\quad
 c\stackrel{\mathrm{def}}{=}\sqrt{gh\Theta},\quad g>0.
\end{equation}
Let $X=(h,v,\Theta)^T$. Fix $\bar X$ with $\bar h,\bar\Theta>0$ and
$0<\bar v<\bar c$, and impose
\begin{equation}\label{app:shallowbc}
 \begin{cases}
 x=0:\quad hv=\bar h\bar v,\quad \Theta=\bar\Theta,\\
 x=L:\quad P=\bar P.
 \end{cases}
\end{equation}
For $C^1$ solutions, \eqref{app:shallow} gives
\begin{equation}\label{sup:app:ripaP}
 P_t+vP_x=-2Pv_x,\qquad v_t+vv_x=-P_x/h.
\end{equation}
In the variables $U=(P,v,\Theta)^T$, the characteristic structure and wave
decomposition are therefore given by \eqref{sup:app:eulA}--\eqref{sup:app:eul34}
and \eqref{sup:app:gaswaves} with $(\rho,S,\gamma)$ replaced by $(h,\Theta,2)$.
In particular, the second field satisfies \eqref{A_2} and \eqref{A_3}.

Only the inlet calculation changes. At $x=0$, $\Theta_t=0$ gives $q_2=0$
and $h_t=P_t/c^2$. The prescribed discharge then yields, with $Z=hc$
and $d=\sqrt{1+Z^2}$,
\begin{equation}\label{sup:app:ripain}
 0=(hv)_t=hv_t+\frac{v}{c^2}P_t
 =-\frac{h}{cd}\bigl((c-v)q_1+(c+v)q_3\bigr).
\end{equation}
At $x=L$, $P_t=0$ again gives $q_1=q_3$. Thus, with $k$ as in \eqref{app:gasgain},
\begin{equation}\label{sup:app:ripaK}
 K_+(0)=\binom{0}{-k},\qquad K_-(0)=(0,1),\qquad
 \rho(|K|)=\sqrt{k}<1.
\end{equation}
The sign change in $K_+(0)$ leaves $|K|$ unchanged, so \eqref{A_1} holds.

\begin{theorem}[Thermal shallow water]\label{th:ripa}
There exist $r,\varepsilon,C,\nu>0$ such that any compatible $C^1$ data
$X_0=(h_0,v_0,\Theta_0)^T$ with
\begin{equation}\label{sup:app:ripadata}
 \|X_0-\bar X\|_\infty\le r,\qquad G_0+\|\Theta_0'\|_{L^1}\le\varepsilon,
 \qquad P_0=\tfrac12 gh_0^2\Theta_0,
\end{equation}
yield a unique global $C^1$ solution of \eqref{app:shallow}--\eqref{app:shallowbc}
with $h,\Theta>0$ and $0<v<c$. For all $t\ge0$, \eqref{app:est} holds and
\begin{equation}\label{sup:app:ripaest}
 \|h_x(t)\|_\infty+\|\Theta_x(t)\|_\infty
 \le Ce^{-\nu t}\bigl(\|\Theta_0'\|_\infty+G_0\bigr).
\end{equation}
The constants are independent of $\|\Theta_0'\|_\infty$, which may be arbitrarily large.
\end{theorem}
\begin{proof}
As in the proof of Theorem~\ref{th:gas}, apply Theorem~\ref{th:global}
with $p=2$ and $M=\|\Theta_0'\|_\infty$. The last estimate follows from
$w_2=\Theta_x$ and $h_x=P_x/c^2-h\Theta_x/(2\Theta)$.
\end{proof}

\subsection*{Example 7.3.~~Traffic flow without relaxation}\label{app:traffic}
Let $X=(\rho,v)^T$ denote the vehicle density and speed. In the variables
$U=(v,Y)^T$, the homogeneous Aw--Rascle--Zhang model
\cite{AwRascle2000,Zhang2002} takes the diagonal form
\begin{equation}\label{app:arz}
 \begin{cases}
 v_t+\bigl((1+\gamma)v-\gamma Y\bigr)v_x=0,\\
 Y_t+vY_x=0,
 \end{cases}
 \qquad Y\stackrel{\mathrm{def}}{=}v+A_0\rho^\gamma,\quad A_0,\gamma>0.
\end{equation}
Fix $\bar X$ with $\bar\rho>0$ and $0<\bar v<\gamma A_0\bar\rho^\gamma$.
We prescribe the inlet flux and outlet speed \cite[Eqs.~(5)--(6)]{YuKrstic2018},
\begin{equation}\label{app:arzbc}
 \begin{cases}
 x=0:\quad \rho v=\bar\rho\bar v,\\
 x=L:\quad v=\bar v.
 \end{cases}
\end{equation}
Near $\bar X$, $\lambda_1=(1+\gamma)v-\gamma Y<0<\lambda_2=v$.
Since $r_1=(1,0)^T$ and $r_2=(0,1)^T$,
\begin{equation}\label{sup:app:arz34}
 \nabla\lambda_1\,r_1=1+\gamma>0,\qquad
 \nabla\lambda_2\,r_2=\nabla(v-\bar v)\,r_2=0.
\end{equation}
Thus the second field satisfies \eqref{A_2} and is tangent to the outlet
manifold, as required by \eqref{A_3}.

At the inlet, $Y=f(v)$ with $f(v)\stackrel{\mathrm{def}}{=}v+A_0(\bar\rho\bar v/v)^\gamma$.
Since the outlet speed is fixed, the linearized feedback matrix satisfies
\begin{equation}\label{sup:app:arzK}
 K=\begin{pmatrix}0&0\\ f'(\bar v)&0\end{pmatrix},\qquad
 f'(\bar v)=1-\frac{\gamma A_0\bar\rho^\gamma}{\bar v},\qquad |K|^2=0.
\end{equation}
Hence $\rho(|K|)=0$ and \eqref{A_1} holds even if $|f'(\bar v)|\ge1$.

\begin{theorem}[Traffic flow without relaxation]\label{th:arz}
There exist $r,\varepsilon,C,\nu>0$ such that any compatible $C^1$ data
$X_0=(\rho_0,v_0)^T$ with
\begin{equation}\label{sup:app:arzdata}
 \|X_0-\bar X\|_\infty\le r,\qquad
 \|v_0'\|_\infty+\|\rho_0'\|_{L^1}\le\varepsilon
\end{equation}
yield a unique global $C^1$ solution of \eqref{app:arz}--\eqref{app:arzbc}
with $\rho>0$ and $0<v<\gamma A_0\rho^\gamma$. For all $t\ge0$,
\begin{equation}\label{sup:app:arzend}
 \begin{aligned}
 E_X(t)&\le Ce^{-\nu t}\|X_0'\|_{L^1},\qquad
 \|v_x(t)\|_\infty\le Ce^{-\nu t}\|v_0'\|_\infty,\\
 \|\rho_x(t)\|_\infty&\le Ce^{-\nu t}
 \bigl(\|\rho_0'\|_\infty+\|v_0'\|_\infty\bigr).
 \end{aligned}
\end{equation}
The constants are independent of $\|\rho_0'\|_\infty$, which may be arbitrarily large.
\end{theorem}
\begin{proof}
Here $w_1=v_x$ and $w_2=Y_x=v_x+\gamma A_0\rho^{\gamma-1}\rho_x$.
Thus $g_0=\|v_0'\|_\infty$ and Lemma~\ref{lem:poincare} gives
$\|u_0\|_{W^{1,1}}+g_0\le C(\|v_0'\|_\infty+\|\rho_0'\|_{L^1})$.
Under the reflection $y=L-x$, the second field becomes the first.
Theorem~\ref{th:global} therefore applies with $p=1$ and $M=\|Y_0'\|_\infty$.
Since $\gamma A_0\rho^{\gamma-1}$ is bounded above and away from zero near
$\bar X$, the same identity for $Y_x$ gives the density gradient bound.
\end{proof}

 \subsection*{Further examples}\label{app:other}
The next two models satisfy $\rho_t+(\rho v)_x=0$,
$\rho(v_t+vv_x)+P_x=0$ and $Y_t+vY_x=0$. Assume $\bar\rho>0$ and
$0<\bar v<\bar c$, where $c^2=(\partial P/\partial\rho)_Y$.
In $(P,v,Y)$ coordinates the coefficient matrix is \eqref{sup:app:eulA}.
The field $r_2=(0,0,1)^T$ has speed $v$, and neither outlet condition
depends on $Y$. Hence \eqref{A_2} and \eqref{A_3} hold.

\smallskip
\noindent\emph{Transverse magnetic field.}
In barotropic magnetogasdynamics \cite{LiuSun2013,LiuSun2020},
$Y=B/\rho$ and $P=p(\rho)+B^2/(2\mu_0)$, where $p'>0$ and $\mu_0>0$.
Then $c^2=p'(\rho)+B^2/(\mu_0\rho)$. We impose
\begin{equation}\label{app:mhd-bc}
 \begin{cases}
 x=0:\quad \rho v=\bar\rho\bar v,\quad Y=\bar Y,\\
 x=L:\quad P=\bar P.
 \end{cases}
\end{equation}
As in Section~\ref{app:ripa}, fixing the mass flux and $Y$ at the inlet
gives $\rho(|K|)^2=(\bar c-\bar v)/(\bar c+\bar v)<1$.

\smallskip
\noindent\emph{Compressible elastic fluid.}
For the model in \cite[Sec.~6.2]{ZhouYang2010} with strain energy
$W(F)=\mu(F-1)^2/2$, $\mu>0$, let $Y=\rho F$ and
$P=p(\rho)-\mu\rho F(F-1)$, where $p'>0$. Then $c^2=p'(\rho)+\mu F^2$.
For $\kappa>0$, we impose
\begin{equation}\label{app:elastic-bc}
 \begin{cases}
 x=0:\quad v=\bar v,\quad F=\bar F=1,\\
 x=L:\quad P-\bar P=\kappa(v-\bar v).
 \end{cases}
\end{equation}
The inlet reflects the acoustic wave with coefficient $-1$.
Since the outlet is independent of $Y$, we obtain
$\rho(|K|)^2=|(\bar\rho\bar c-\kappa)/(\bar\rho\bar c+\kappa)|<1$.

\smallskip
\noindent\emph{Planar elastic string.}
For a string with stretch vector $a$ and velocity $v$, consider $a_t=v_x$
and $v_t=(T(r)a/r)_x$, where $r=|a|>0$ and
$c_L^2=T'(r)>c_T^2=T(r)/r>0$ \cite{Shearer1985}. For related half-line problems see
\cite{LiWang2009} and \cite[Sec.~6.1]{ZhouYang2010}.
On $[0,L]$ we impose, for $\kappa>0$,
\begin{equation}\label{app:string-bc}
 \begin{cases}
 x=0:\quad v-c_Ta=\bar v-\bar c_T\bar a,\\
 x=L:\quad T(r)a/r+\kappa v=T(\bar r)\bar a/\bar r+\kappa\bar v.
 \end{cases}
\end{equation}
For $e\perp a$, the left-going transverse direction $(e,c_Te)$ leaves
both $r$ and $v-c_Ta$ unchanged to first order. Thus \eqref{A_2} and
\eqref{A_3} hold and the left transverse reflection coefficient vanishes.
The two modes decouple at equilibrium. The longitudinal reflection
coefficients $-((\bar c_L-\bar c_T)/(\bar c_L+\bar c_T))^2$ and
$(\kappa-\bar c_L)/(\kappa+\bar c_L)$ have modulus less than one,
giving \eqref{A_1}.

\smallskip
\noindent\emph{Global existence and decay.}
Consider compatible $C^1$ initial data sufficiently close to equilibrium
in $W^{1,1}$. In the two fluid models, the initial gradient of $B/\rho$
or $\rho F$, respectively, may be arbitrarily large in $L^\infty$ provided
$\|P_0'\|_\infty+\|v_0'\|_\infty$ is small. For the string, the initial
gradient of the left-going transverse wave may be arbitrarily large if
the other three wave gradients are initially small in $L^\infty$.
In each case, Theorem~\ref{th:global} yields a unique global classical
solution that converges exponentially to equilibrium in $W^{1,1}$.
Neither the smallness threshold nor the decay rate depends on the peak
initial gradient in the distinguished family.


\section{\large Counterexamples and sharpness of the assumptions}\label{sec:counterexamples}

In this section,  we  examine the role of the three assumptions
in \thref{th:global}. If \eqref{A_1} is weakened, repeated boundary
reflections can amplify the total variation. If \eqref{A_2} or \eqref{A_3}
holds only at equilibrium, gradients can blow up in finite time.

\begin{remark}[Boundary reflections and instability in $W^{1,1}$]\label{ex:S_2}
If \eqref{A_1} is weakened to \hyperref[S_r]{$(S_2)$},
the zero equilibrium may be Lyapunov unstable in
$W^{1,1}(0,1)$, even under \eqref{A_2} and \eqref{A_3}.
To illustrate this, we construct a linearly degenerate system
in which repeated boundary reflections generate arbitrarily
large total variation from arbitrarily small $W^{1,1}$
initial data.
\end{remark}

Let$J=[0,1]$ and $ u=(d,\psi_2,\psi_1,y,z,\phi_2,\phi_1)^T$ satisfy
\begin{equation}\label{ex:transport}
 u_t+A(u)u_x=0,\qquad
 A(u)=\operatorname{diag}\left(-3,-2,-\tfrac43,-1,1,\tfrac{2}{1+z},4\right).
\end{equation}
 Let $\phi=(\phi_1,\phi_2)^T$ and $\psi=(\psi_1,\psi_2)^T$.
We impose the feedback boundary conditions
\begin{equation}\label{ex:feedback}
 \begin{cases}
 x=0:\quad \phi=\tfrac23 H\psi,\quad z=y/2,\\
 x=1:\quad \psi=\tfrac9{10}\phi,\quad y=z/2,\quad d=0,
 \end{cases}
 \qquad H=\begin{pmatrix}1&1\\1&-1\end{pmatrix}.
\end{equation}
Near the equilibrium $u=0$, the system is strictly hyperbolic
and all characteristic fields are linearly degenerate.
Since the boundary conditions at $x=0$ do not involve $d$,
the first characteristic field $r_1=e_1$ is tangent to the
boundary manifold at $x=0$. Thus \eqref{A_2} and \eqref{A_3}
hold for $p=1$. 
From $H^TH=2I_2$ and $\rho(|H|)=2$, we get
\begin{equation}\label{ex:tv-spectra}
 \rho_2(K)\le\|K\|_{2\to2}=\frac{2\sqrt{2}}{3}<1,
 \qquad
 \rho(|K|)^2=\frac35\rho(|H|)=\frac65>1.
\end{equation}
Hence \hyperref[S_r]{$(S_2)$} holds, whereas \eqref{A_1} fails.
 
Following the time-delay approach of Coron and Nguyen~\cite{CoronNguyen2015},
we trace characteristics to derive delay equations for the boundary
traces at $x=0$. The dependence of the speed of $\phi_2$ on $z$ allows
us to separate the return times. For any prescribed number of round
trips, we choose the initial profile narrow enough to keep the returning
waves disjoint in time.

 Fix $s_*\in I=(1,2^{3/4})$. Choose a nonnegative function
$\varphi\in C_c^\infty(0,1)$ with $\operatorname{TV}(\varphi)=1$
and extend it by zero to $\mathbb R$. For each sufficiently large
integer $N$, set
\[
 \varepsilon_N=\left(\frac56\right)^{N/2},\qquad
 c_N=2(\sqrt{2}-1)\varepsilon_N,\qquad
 h_N=2^{-N}c_N,\qquad
 P_N(s)\stackrel{\mathrm{def}}{=}
 \varepsilon_N\varphi\left(\frac{s-s_*}{h_N}\right).
\]
Then $\operatorname{supp}P_N\subset(s_*,s_*+h_N)\subset I$ and
$\operatorname{TV}(P_N)=\varepsilon_N$.
We prescribe the initial data
\begin{equation}\label{eq:tv-return-data}
u(0,x)=u_0^{(N)}(x)\stackrel{\mathrm{def}}{=}
\bigl(0,0,P_N(2^{3x/4}),\varepsilon_N2^{1-x},
\varepsilon_N2^x,0,0\bigr)^T,\qquad x\in[0,1].
\end{equation}
The functions $d=0$, $y=\varepsilon_N2^{1-x-t}$ and
$z=\varepsilon_N2^{x-t}$ solve their respective equations and
satisfy the boundary conditions.
Since $\phi$ and $\psi$ initially vanish near both endpoints,
the compatibility conditions are satisfied to all orders.
By the change of variables $s=2^{3x/4}$, we obtain
\[\|\partial_x\psi_1(0)\|_{L^1}
=\int_I|P_N'(s)|\,\mathrm ds
=\operatorname{TV}(P_N)=\varepsilon_N.\]
Consequently,
\[\|u_0^{(N)}\|_{W^{1,1}}\le C\varepsilon_N\to0
 \qquad\text{as }N\to\infty,\]
where $C$ is independent of $N$.
With $z$ explicitly determined, the method of characteristics
and successive boundary reflections yield a global smooth solution.

A wave leaving $x=0$ at time $t_0$ along a $\phi_i$-characteristic
returns to $x=0$ along a $\psi_i$-characteristic after reflection
at $x=1$. In the variable $s=2^t$, the return maps are
\begin{equation}\label{ex:maps}
 R_1(s)=2s,\qquad R_2(s)=2s+c_N.
\end{equation}
Indeed, the first round trip takes $1/4+3/4=1$ unit of time.
For the second, write $s=2^{t_0}$. Along the $\phi_2$-characteristic,
\[
 \frac{\mathrm dt}{\mathrm dx}=\frac{1+\varepsilon_N2^{x-t}}2,
 \qquad t(0)=t_0,\qquad
 2^{t(x)-x/2}=s+\varepsilon_N(2^{x/2}-1).
\]
The return trip along the $\psi_2$-characteristic takes $1/2$ unit
of time, so
\[
 R_2(s)=2^{t(1)+1/2}
 =2s+2(\sqrt{2}-1)\varepsilon_N=2s+c_N.
\]

\noindent{\bf Growth of total variation.}
  Define $U_i(s)\stackrel{\mathrm{def}}{=}\psi_i(\log_2s,0)$ for
$s\ge1$ and $i=1,2$. Since $\psi_1$ travels to the left at speed
$4/3$, its initial profile reaches $x=0$ with trace
$U_1(s)=\psi_1(0,\tfrac43\log_2s)=P_N(s)$ on $I$.
All other initial profiles in $\phi$ and $\psi$ vanish. Hence,
before the respective first returns,
\[
 U_1(s)=P_N(s)\quad(1\le s<2),\qquad
 U_2(s)=0\quad(1\le s<2+c_N).
\]
Combining \eqref{ex:feedback} and \eqref{ex:maps} gives, for $s\ge1$,
\begin{equation}\label{eq:tv-return-recurrence}
 \begin{cases}
 U_1(R_1(s))=\gamma(U_1(s)+U_2(s)),\\
 U_2(R_2(s))=\gamma(U_1(s)-U_2(s)),
 \end{cases}
 \qquad \gamma=\frac23\cdot\frac9{10}=\frac35.
\end{equation}
As illustrated in Figure~\ref{fig:tv-return-split}, each wave gives
rise to two waves after one round trip, each with $\gamma$ times the
original amplitude and a possible change of sign. By induction,
after $j$ round trips, $1\le j\le N$, the initial wave generates
$2^j$ waves of the form
\begin{equation}\label{ex:traces}
 P_{j,k}(s)=\pm\gamma^j P_N\left(\frac{s-kc_N}{2^j}\right),
 \qquad k=0,\ldots,2^j-1.
\end{equation}
Indeed, $R_1$ and $R_2$ send the index $k$ to $2k$ and $2k+1$,
respectively. Thus the even indices correspond to $U_1$ and the
odd indices to $U_2$.

\begingroup
\setlength{\intextsep}{4pt plus 1pt minus 1pt}
\begin{figure}[!htb]
 \centering
 \begingroup
 \definecolor{tvone}{RGB}{20,73,118}
 \definecolor{tvtwo}{RGB}{161,62,20}
 \definecolor{tvaxis}{RGB}{76,88,96}
 \begin{tikzpicture}[x=.105\linewidth,y=1cm,font=\small,>=stealth,
   stytvone/.style={tvone,line width=1.05pt},
   stytvtwo/.style={tvtwo,line width=1.05pt,dash pattern=on 2.5pt off 1.1pt}]
 \newcommand{\TVwave}[4]{%
   \begin{scope}[shift={(#1,0)}]
    \path[fill=#4!10] (-#2,0)
       -- plot[domain=-.999:.999,samples=65,variable=\rval]
       ({#2*\rval},{#3*exp(1-1/(1-\rval*\rval))}) -- (#2,0) -- cycle;
    \draw[sty#4] plot[domain=-.999:.999,samples=65,variable=\rval]
       ({#2*\rval},{#3*exp(1-1/(1-\rval*\rval))});
   \end{scope}}
 \node[font=\small] at (.5,1.33) {Round $N-1$};
 \node[font=\small] at (5.68,1.33) {Round $N$};
 \draw[tvaxis,->] (-.58,0)--(1.98,0) node[right] {$s$};
 \node[tvaxis] at (1.53,.23) {$\cdots$};
 \TVwave{0}{.1875}{.91}{tvone}
 \TVwave{1}{.1875}{.91}{tvtwo}
 \node[tvone,below] at (0,-.02) {$U_1$};
 \node[tvtwo,below] at (1,-.02) {$U_2$};
 \draw[->,thick,tvaxis] (2.40,.37)--(3.49,.37)
    node[midway,above,font=\footnotesize] {one round trip};
 \begin{scope}[shift={(4.18,0)}]
   \draw[tvaxis,->] (-.55,0)--(4.10,0) node[right] {$s$};
   \node[tvaxis] at (3.73,.23) {$\cdots$};
   \TVwave{0}{.375}{.546}{tvone}
   \TVwave{1}{.375}{.546}{tvtwo}
   \TVwave{2}{.375}{.546}{tvone}
   \TVwave{3}{.375}{-.546}{tvtwo}
   \foreach \xval in {0,2}{\node[tvone,below] at (\xval,-.02) {$U_1$};}
   \node[tvtwo,below] at (1,-.02) {$U_2$};
   \node[tvtwo,above] at (3,.02) {$U_2$};
   \draw[tvaxis,densely dotted] (0,.57)--(0,.96) (1,.57)--(1,.96);
   \draw[tvaxis,<->] (0,.86)--(1,.86)
       node[midway,fill=white,inner sep=1.2pt] {$c_N$};
 \end{scope}
 \end{tikzpicture}
 \endgroup
 \caption{The first two waves of round $N-1$ and the four waves they
 generate in round $N$. Each amplitude is multiplied by $\gamma=3/5$
 and the combined total variation by $2\gamma=6/5$. The horizontal
 axes are shifted separately. The first two peaks in round $N$
 are separated by $c_N$ in the variable $s=2^t$.}
 \label{fig:tv-return-split}
\end{figure}
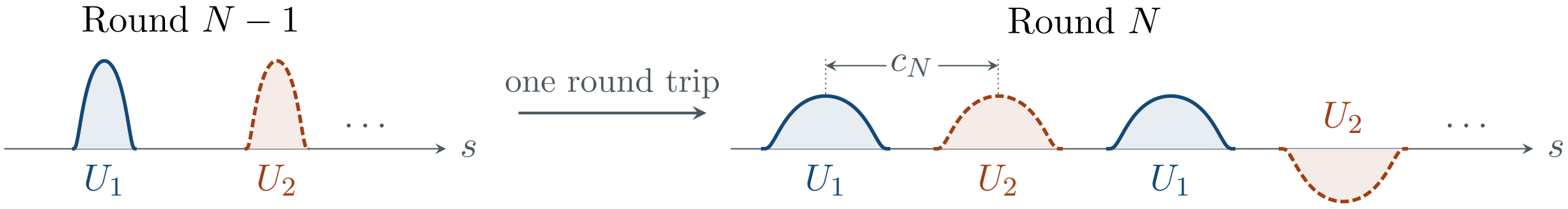
\endgroup
The key point is that the supports are pairwise disjoint.
Since $2^jh_N=2^{j-N}c_N\le c_N$ for $1\le j\le N$, we have
\[
 \begin{aligned}
 \operatorname{supp}P_{j,k}
 &=2^j\operatorname{supp}P_N+kc_N\subset
 \bigl(2^js_*+kc_N,\,2^js_*+(k+1)c_N\bigr).
 \end{aligned}
\]
These intervals are disjoint for fixed $j$. Moreover, for
sufficiently large $N$, $s_*+c_N<2^{3/4}$, so
\[
 \bigcup_{k=0}^{2^j-1}\operatorname{supp}P_{j,k}
 \subset 2^j(s_*,s_*+c_N)\subset 2^jI.
\]
Since $2^{3/4}<2$, the intervals $2^jI$ are pairwise disjoint.
No later return can reach $2^NI$, since $R_i(s)\ge 2s$.
By a change of variables,
$\operatorname{TV}(P_{j,k})=\gamma^j\operatorname{TV}(P_N)
=\gamma^j\varepsilon_N$.
On $2^jI$, each trace consists of $2^{j-1}$ waves with disjoint
supports. Their total variations therefore add, giving
\begin{equation}\label{eq:tv-return-sum}
 \operatorname{TV}_{2^jI}(U_i)
 =2^{j-1}\gamma^j\varepsilon_N
 =\frac12\left(\frac65\right)^j\varepsilon_N,
 \qquad i=1,2,\quad 1\le j\le N.
\end{equation}
Including the initial trace, we obtain
\[
 \sum_{i=1}^2\operatorname{TV}_{2^jI}(U_i)
 =\left(\frac65\right)^j\varepsilon_N,\qquad 0\le j\le N.
\]
Thus the amplitude of each wave decreases, while the combined total
variation of the two traces grows by a factor of $2\gamma=6/5$
per round trip.  
Along the $\psi_1$-characteristics,
\[
 \psi_1(N,x)=\psi_1\left(N+\frac{3x}{4},0\right)
 =U_1(2^{N+3x/4}).
\]
Since $x\mapsto 2^{N+3x/4}$ maps $(0,1)$ monotonically onto $2^NI$,
\eqref{eq:tv-return-sum} with $j=N$ yields
\begin{equation}\label{eq:tv-return-growth}
 \begin{aligned}
 \|u^{(N)}(N)\|_{W^{1,1}}
 &\ge\|\partial_x\psi_1(N)\|_{L^1}
 =\operatorname{TV}_{2^NI}(U_1)\\
 &=\frac12\left(\frac65\right)^N\varepsilon_N
 =\frac12\left(\frac65\right)^{N/2}
 \longrightarrow+\infty
 \quad\text{as }N\to\infty.
 \end{aligned}
\end{equation}
Together with $\|u_0^{(N)}\|_{W^{1,1}}\to0$, this proves Lyapunov
instability of the zero equilibrium in $W^{1,1}(0,1)$.

Moreover, the disjoint supports and $\gamma<1$ imply
$|U_i(s)|\le\|P_N\|_\infty$ for $1\le s\le 2^N$.
The feedback conditions \eqref{ex:feedback} then bound the incoming
values of $\phi$ at $x=0$ by $C\varepsilon_N$. Propagating this
bound to $x=1$ and back along characteristics, and using the explicit
formulas for $d,y,z$, we obtain
\[
 \sup_{0\le t\le N}\|u^{(N)}(t)\|_{L^\infty}
 \le C\varepsilon_N\longrightarrow0.
\]
Thus the instability in $W^{1,1}$ occurs while the solution remains
uniformly close to equilibrium.
$\square$

\vspace{2mm}

The following two examples show that, in \thref{th:global},
imposing either \eqref{A_2} or \eqref{A_3} only at equilibrium
may lead to finite-time gradient blow-up.
In the first example, blow-up results from nonlinear
self-interaction in the interior. In the second, boundary
reflection generates a compressive wave in a genuinely
nonlinear characteristic family.

In both examples, let $L=1$, $u=(a,b)^T$ and $p=1$.
Choose a nonnegative, even, nonconstant function
$\varphi\in C_c^\infty(-1,1)$ normalized by
$\max(\varphi^2)'=-\min(\varphi^2)'=1$.
For $0<h\ll1$, prescribe the initial data
\begin{equation}\label{ex:initial-data}
 a_0(x)=h\varphi\left(\frac{x-2h}{h^3}\right),
 \qquad b_0(x)=0.
\end{equation}
Since the initial data vanish near both endpoints,
the compatibility conditions hold.
In both systems, the eigenvectors are the coordinate vectors.
A direct calculation gives
\begin{equation}\label{ex:size}
 \|u_0\|_{W^{1,1}}
 =h^4\|\varphi\|_1+h\|\varphi'\|_1,\qquad
 g_0=0,\qquad M=h^{-2}\|\varphi'\|_\infty,
\end{equation}
where the norms of $\varphi$ and $\varphi'$ are taken on $\R$.

\begin{remark}[Violation of \eqref{A_2}]\label{rem:A_2}
Consider
\begin{equation}\label{ex:A_2}
 \begin{cases}
 a_t+(-1+a^2)a_x=0,\qquad b_t+(1+b)b_x=0,\\
 b(t,0)=0,\qquad a(t,1)=0.
 \end{cases}
\end{equation}
Since $K=0$ and $\nabla B^0 r_1=0$, both
\eqref{A_1} and \eqref{A_3} hold.
However, $\nabla\lambda_1 r_1=2a$ vanishes at equilibrium
but does not vanish identically in any neighborhood of it.

Clearly, $b\equiv0$. Along the first characteristic
issuing from $(0,\xi)$, we have
\begin{equation}\label{ex:A_2char}
 X(t,\xi)=\xi+(-1+a_0(\xi)^2)t,\qquad
 a_x(t,X(t,\xi))
 =\frac{a_0'(\xi)}{1+t(a_0^2)'(\xi)}.
\end{equation}
Since $\min(a_0^2)'=-1/h$, the denominator first vanishes
at $t=h$, with $a_0'(\xi)\ne0$ at any minimizer.
Moreover, for $\xi\in\operatorname{supp}a_0$,
\[
 X(t,\xi)\ge 2h-h^3-t>0,\qquad 0\le t\le h.
\]
Thus gradient blow-up occurs before the wave reaches
the boundary. In particular, $T_{\max}=h$ and
\[
 \|a_x(t)\|_\infty\longrightarrow+\infty
 \quad\text{as }t\ \rightarrow h^-,
 \qquad
 \|u(t)\|_\infty\le h\|\varphi\|_\infty.
\]
\end{remark}

 \begin{remark}[Violation of \eqref{A_3}]\label{rem:A_3}
With the same initial data \eqref{ex:initial-data}, consider
\begin{equation}\label{ex:A_3}
 \begin{cases}
 a_t-a_x=0,\qquad b_t+(1+b)b_x=0,\\
 b(t,0)=a(t,0)^2,\qquad a(t,1)=0.
 \end{cases}
\end{equation}
Again, $K=0$ and the first characteristic field is linearly
degenerate. Thus \eqref{A_1} and \eqref{A_2} hold.
On the boundary manifold $b=a^2$, however,
$\nabla B^0 r_1=-2a$ vanishes only at equilibrium.
Extending $a_0$ by zero outside $[0,1]$, we obtain
$a(t,x)=a_0(x+t)$. The outgoing $a$-wave generates
an incoming $b$-wave at $x=0$ with boundary value
\[
 F(s)\stackrel{\mathrm{def}}{=}b(s,0)=a_0(s)^2.
\]
Along the second characteristic issuing from $(s,0)$,
we have $b(t,X(t,s))=F(s)$. Differentiating this identity
with respect to $s$ yields
\begin{equation}\label{ex:A_3char}
 X(t,s)=(1+F(s))(t-s),\qquad
 b_x(t,X(t,s))
 =\frac{F'(s)}{F'(s)(t-s)-(1+F(s))}.
\end{equation}
Since $\max F'=1/h$, the first time at which
$\partial_sX(t,s)$ vanishes is
\begin{equation}\label{ex:A_3time}
 T_h\stackrel{\mathrm{def}}{=}
 \min_{F'(s)>0}\left(s+\frac{1+F(s)}{F'(s)}\right)
 =3h+O(h^3).
\end{equation}
Indeed, $|s-2h|\le h^3$ whenever $F'(s)>0$, and
$0\le F(s)\le Ch^2$. Hence
\[
 3h-h^3\le T_h\le 3h+Ch^3,
\]
where the upper bound follows by choosing $s$ such that
$F'(s)=1/h$.
For $t<T_h$, the incoming characteristics remain ordered
since $\partial_sX(t,s)<0$. Moreover, the reflected wave
travels only a distance of order $h$ by $T_h$.
Thus gradient blow-up occurs in the interior and
$T_{\max}=T_h$. More precisely, if $s_h$ is a minimizer
in \eqref{ex:A_3time}, then
\[
 b_x(t,X(t,s_h))=-\frac{1}{T_{\max}-t},
 \qquad s_h\le t<T_{\max},
\]
while $\|b(t)\|_\infty\le Ch^2$.
\end{remark}

In both examples,
\[
 \|u_0\|_{W^{1,1}}+g_0\longrightarrow0,\qquad
 M\longrightarrow+\infty,\qquad
 T_{\max}\longrightarrow0
 \quad\text{as }h\to0.
\]
Thus, even under \eqref{A_1}, imposing either \eqref{A_2}
or \eqref{A_3} only at equilibrium may lead to finite-time
gradient blow-up for arbitrarily small $W^{1,1}$ initial
data. These examples do not imply instability for small
$C^1$ initial data.

\medskip

\noindent {\bf Acknowledgements.}
The author  was supported   by the Natural Science
Foundation of Shandong Province of China (No.
ZR2025MS07).
\vspace{2mm}

\noindent\textbf{Disclosure on AI Use.}
The author used ChatGPT (OpenAI) to assist with the mathematical analysis
and manuscript preparation. The author assumes responsibility for all content.


\end{document}